\documentclass[preprint,12pt]{elsarticle}
\usepackage[T1]{fontenc}
\usepackage{lmodern,amsmath,amssymb,amsthm}
\usepackage{microtype}
\usepackage[hidelinks]{hyperref}
\hypersetup{pdftitle={Resolvability of feebly compact and countably compact spaces},
            pdfauthor={Anton E. Lipin}}
\biboptions{sort&compress}
\newtheorem{theorem}{Theorem}[section]
\newtheorem{lemma}[theorem]{Lemma}
\newtheorem{proposition}[theorem]{Proposition}
\newtheorem{corollary}[theorem]{Corollary}
\theoremstyle{definition}
\newtheorem{definition}[theorem]{Definition}
\newtheorem{problem}[theorem]{Problem}
\theoremstyle{remark}

\newcommand{\cf}{\operatorname{cf}}
\newcommand{\cl}{\operatorname{cl}}

\newcommand{\RO}{\operatorname{RO}}
\newcommand{\ZFC}{\mathsf{ZFC}}
\newcommand{\GCH}{\mathsf{GCH}}
\newcommand{\CH}{\mathsf{CH}}
\newcommand{\Pp}{\mathcal P}
\newcommand{\U}{\mathcal U}
\newcommand{\I}{\mathcal I}
\newcommand{\R}{\mathcal R}
\newcommand{\PP}{\mathbb P}
\newcommand{\C}{2^\omega}
\newcommand{\restr}{\mathord{\upharpoonright}}
\newcommand{\Q}{\mathsf Q}
\newcommand{\sepstar}{\mathsf T}
\newcommand{\Fn}{\operatorname{Fn}_{\le\omega}}
\newcommand{\cov}{\operatorname{cov}}
\newcommand{\pp}{\operatorname{pp}}
\newcommand{\cc}{\mathfrak c}
\begin{document}
\begin{frontmatter}
\title{Resolvability of feebly compact and~countably~compact~spaces}
\author{Anton E. Lipin}
\address{Krasovskii Institute of Mathematics and Mechanics,\\ Ural Federal University, Yekaterinburg, Russia}
\ead{tony.lipin@yandex.ru}
\begin{abstract}
Every crowded $\pi$-regular feebly compact space is $\cc$-resolvable. In particular, this holds for every crowded Tychonoff pseudocompact space. Assuming the consistency of $\ZFC$ with an $\omega_1$-strongly compact cardinal, we obtain a model of $\ZFC+\CH$ in which for every regular cardinal $\lambda>\cc$ there is a connected, locally connected Tychonoff pseudocompact space of cardinality and dispersion character $\lambda$ that is not $\cc^+$-resolvable. In $\ZFC$, every $\pi$-regular countably compact space $X$ with $|X|=\Delta(X)=\lambda$ infinite is $\cf\lambda$-resolvable. It is maximally resolvable if $\lambda$ is regular or has countable cofinality. Under the generalized continuum hypothesis every $\pi$-regular countably compact space is maximally resolvable. We include Hausdorffness in the definition of $\pi$-regularity. All new results in this paper were obtained with the assistance of ChatGPT, and the four main theorems have been formalized in Lean modulo several published results.
\end{abstract}
\begin{keyword}
resolvability, feebly compact spaces, pseudocompact spaces, countably compact spaces, cardinal arithmetic, saturated ideals
\MSC[2020] 54A25, 54D30, 54A35, 03E04, 03E55
\end{keyword}
\end{frontmatter}
\thispagestyle{plain}

\section{Introduction and preliminaries}

Throughout the paper spaces are nonempty. For a cardinal $\kappa\ge1$, a space $X$ is $\kappa$-resolvable if it admits $\kappa$ pairwise disjoint dense subsets. Equivalently, there is a map $f:X\to\kappa$ such that $f[U]=\kappa$ for every nonempty open $U\subseteq X$. The dispersion character $\Delta(X)$ is the least cardinality of a nonempty open subset of $X$. We call $X$ maximally resolvable if it is $\Delta(X)$-resolvable, and crowded if it has no isolated points.

We identify cardinals with initial ordinals and take regular cardinals to be infinite. We write $\cc=2^{\aleph_0}$ for the cardinality of the continuum and $2^\omega$ for the Cantor space.

By a $\pi$-regular space we mean a Hausdorff space in which every nonempty open set $U$ contains a nonempty open set $V$ with $\cl_X V\subseteq U$. Feeble compactness means that every locally finite family of nonempty open sets is finite. A Tychonoff space is a completely regular Hausdorff space. It is pseudocompact if every continuous real-valued function on it is bounded. A set is somewhere dense if its closure has nonempty interior. We write $\cl A=\cl_X A$ when the ambient space is clear.

The resolvability of spaces satisfying compactness-like conditions is a longstanding problem. Juh\'asz, Soukup and Szentmikl\'ossy \cite{JSS} reduced the problem for crowded feebly compact $\pi$-regular spaces to a colouring problem on powers of discrete spaces. More precisely, write $\widehat c(X)$ for the least cardinal $\kappa$ for which $X$ has no disjoint family of $\kappa$ nonempty open sets. Their sufficient condition for $\mu$-resolvability is that, for each $\kappa<\widehat c(X)$, the space $\kappa^\omega$ (with $\kappa$ discrete) admit a colouring into $\mu$ colours realizing all colours on every Cantor copy. In particular, they obtained $\cc$-resolvability when $c(X)<\cc^{+\omega}$, where $c(X)$ is the supremum of the sizes of disjoint families of nonempty open sets. They also removed the restriction on cellularity under additional cardinal-arithmetic and square hypotheses. Our first theorem gives the unrestricted bound in $\ZFC$.

The examples in Theorem~\ref{mainsharp} build on the construction of connected pseudocompact spaces in \cite{LipPseudo}. For countably compact spaces, \cite[Corollary~5.1 and the remark following Theorem~4.6]{LipCAP} already gives maximal resolvability for $\pi$-regular $X$ with $|X|=\Delta(X)$ and $\cf|X|=\omega$. Proposition~\ref{cfomega} gives a local version in which only the ambient space is assumed countably compact. For uncountable cofinality we obtain the bound in Theorem~\ref{maincf} and, under $\GCH$, maximal resolvability without any restriction on $|X|$ or $\Delta(X)$. See also \cite{LipPoint} for resolvability at a point and related compactness conditions.

\begin{theorem}\label{mainfeeble}
Every crowded $\pi$-regular feebly compact space is $\cc$-resolvable.
\end{theorem}
\begin{theorem}\label{mainsharp}
Assume that $\ZFC$ with an $\omega_1$-strongly compact cardinal is consistent. Then $\ZFC+\CH$ has a model in which, for every regular cardinal $\lambda>\cc$, there is a connected, locally connected Tychonoff pseudocompact space $X$ with the following properties. Every nonempty open subspace of $X$ has cardinality $\lambda$ and is $\cc$-resolvable but not $\cc^+$-resolvable. Every pairwise disjoint family of somewhere dense subsets of $X$ has size at most $\cc$. If $\lambda\ge 2^\cc$, every subset of $X$ of size less than $\lambda$ is nowhere dense, and any family of $\cc^+$ somewhere dense subsets of $X$ contains two members whose intersection has size $\lambda$.
\end{theorem}
\begin{theorem}\label{maincf}
Let $X$ be a $\pi$-regular countably compact space in which every nonempty open set has the same infinite cardinality $\lambda$. Then $X$ is $\cf\lambda$-resolvable.
\end{theorem}
\begin{theorem}\label{maingch}
Under $\GCH$, every $\pi$-regular countably compact space is maximally resolvable.
\end{theorem}

The proof of Theorem~\ref{mainfeeble} proceeds by contradiction. On an open set with no nonempty $\cc$-resolvable open subspace, we first study the least length of a list of Boolean partitions without dense common refinements. Branch realization converts such refinements into addresses in products of discrete spaces. Colourings of these products, together with stationary-set arguments, restrict the possible widths and lengths of the partitions. The tree theorems of Shelah then exclude the remaining non-strong-limit cases, and a separate pruning argument handles the strong-limit case. See Sections~\ref{sec:partitions}--\ref{sec:width}.

Section~\ref{sec:sharp} proves Theorem~\ref{mainsharp} by a single forcing construction. Sections~\ref{sec:countable} and~\ref{sec:singular} prove Theorems~\ref{maincf} and~\ref{maingch} independently of Theorem~\ref{mainfeeble}. The hypothesis on open sets in Theorem~\ref{maincf} is equivalent to $|X|=\Delta(X)=\lambda$. In the proof of Theorem~\ref{maingch}, each nonempty open set contains an open subspace with this property, obtained by minimizing cardinality. Countable compactness is used only in the ambient space.

\begin{lemma}\label{glue}
A space $Z$ is $\kappa$-resolvable if each nonempty open set in $Z$ contains a nonempty $\kappa$-resolvable subspace.
\end{lemma}
\begin{proof}
Choose a maximal pairwise disjoint family of such subspaces. Its union is dense in $Z$, since otherwise a further member could be added. In each member choose $\kappa$ disjoint dense sets. For each $\xi<\kappa$, take the union of the sets of index $\xi$ over the family. The resulting sets are disjoint and dense in $Z$.
\end{proof}
\begin{corollary}\label{pseudocor}
Every crowded Tychonoff pseudocompact space and every crowded $\pi$-regular countably compact space is $\cc$-resolvable.
\end{corollary}
\begin{proof}
Every Tychonoff space is $\pi$-regular. If $(U_n)_{n<\omega}$ is a locally finite family of distinct nonempty open subsets of a Tychonoff space, choose $x_n\in U_n$ and continuous $u_n:X\to[0,1]$ with $u_n(x_n)=1$ and $u_n=0$ outside $U_n$. Then $\sum_{n<\omega}(n+1)u_n$ is continuous and unbounded. Thus pseudocompactness implies feeble compactness. Now let $(U_n)_{n<\omega}$ be a sequence of distinct nonempty open sets in a countably compact space and choose $x_n\in U_n$. The closed sets $\cl\{x_n:n\ge m\}$ have a common point, each neighbourhood of which meets infinitely many of the $U_n$. Hence countable compactness also implies feeble compactness. Apply Theorem~\ref{mainfeeble}.
\end{proof}

\section*{Lean formalization and its assumptions}
\addcontentsline{toc}{section}{Lean formalization and its assumptions}

The formalization of Theorems~\ref{mainfeeble}--\ref{maingch} uses Lean~4.33.1 and mathlib. The source files and instructions for checking the proofs are available at
\begin{center}
\small\url{https://github.com/antonlipin96/compactness-resolvability}
\end{center}
We refer to \href{https://github.com/antonlipin96/compactness-resolvability/tree/d8c556554e086c0f2e1591978e07794826604b98}{commit \texttt{d8c5565}}. Seven external results enter as explicit hypotheses. We use the identifiers from the repository.

\paragraph{Theorem~\ref{mainfeeble}}
The proof uses the following four results in the notation of Section~\ref{sec:pcf}.
\begin{list}{}{\settowidth{\labelwidth}{(PCF-01)}\setlength{\leftmargin}{\dimexpr\labelwidth+\labelsep\relax}}
\item[(SH-01)] For an uncountable regular first exponent $d$, we use the dichotomy in Proposition~\ref{shelah}(1) from the second case of the proof of \cite[Lemma~3.3]{Shelah}. Lean derives the required inequality $2^{<d}<2^d$ from the first-exponent condition. In (B) we require the trees with levels of size less than $\mu$ only for successor branch bounds $a^+\le 2^d$ with $a$ infinite.
\item[(SH-02)] For singular $d$ with $d<2^{<d}<2^d$, we use both tree bounds in Proposition~\ref{shelah}(2) \cite[Claim~3.4(3)]{Shelah}.
\item[(SH-03)] For the sequence of first jumps in Proposition~\ref{shelah}(3), we use \cite[Claim~3.4(1)]{Shelah}. For infinitely many $n$, a single tree size $\mu_n\in[d_n,d_{n+1})$ works for all the regular branch bounds $v\le 2^{d_n}$.
\item[(PCF-01)] For $\omega_1\le\cf s\le d$ and $d^+<s$, we use the inequality
\[
  \cov(s,s,d^+,\omega_1)\le\pp_{\Gamma(d^+,\omega_1)}(s)
\]
from \cite[Theorem~1.5.1]{Eisworth} in the proof of Lemma~\ref{power}.
\end{list}

\paragraph{Theorem~\ref{mainsharp}}
The formal statement is an implication between consistency assertions in a first-order tableau calculus. The completeness theorem for this calculus gives the equivalent formulation in terms of models. Both the theorem and Corollary~\ref{threshold} use the assumption that $\ZFC$ proves the formal sentences expressing the following three results.
\begin{list}{}{\settowidth{\labelwidth}{(PCF-01)}\setlength{\leftmargin}{\dimexpr\labelwidth+\labelsep\relax}}
\item[(BM-01)] If $\zeta$ is $\omega_1$-strongly compact, $t>\zeta$ is singular and $2^{\cf t}<t$, then $t^{\cf t}\le t^+$. This is the part of SCH used from Bagaria and Magidor~\cite{BagariaMagidor}.
\item[(RE-01)] A Dedekind complete ordered field exists \cite[Chapter~10, \S2, Theorem~2.8]{HrbacekJech}.
\item[(LP-01)] If $\tau$ is an uncountable cardinal and $L$ is a $T_1$ space with at least two points and density at most $\tau$, then $L^{2^\tau}$ has a submaximal subspace of cardinality $\tau$ meeting every nonempty open set of the power in $\tau$ points \cite[Theorem~3.3]{LipPseudo}.
\end{list}
Lean checks the interpretation of these sentences and the consistency transfer without assuming the existence of a transitive model. The project does not supply the three derivations in $\ZFC$.

\paragraph{Theorems~\ref{maincf} and~\ref{maingch}}
Neither proof uses any of the seven results above. Theorem~\ref{maingch} takes $\GCH$ as an explicit hypothesis.

The project introduces no new Lean axioms. Lean verifies the deductions from the formal hypotheses. Comparing these hypotheses with the cited results and the formal conclusions with the statements above is a separate mathematical task.

\section{Refining partitions and the realization of branches}\label{sec:partitions}

For Sections~\ref{sec:partitions}--\ref{sec:width}, suppose towards a contradiction that a crowded $\pi$-regular feebly compact space $X$ is not $\cc$-resolvable. By Lemma~\ref{glue}, there is a nonempty open $U\subseteq X$ with no nonempty $\cc$-resolvable open subspace. Unless stated otherwise, open sets used as tests or nodes are nonempty. Put $\chi=\cf\cc>\omega$ by K\"onig's theorem. All closures of nodes are taken in $X$.

Write $B=\RO(U)$ for the complete Boolean algebra of regular open sets of $U$. Its order is inclusion, joins are interiors of closures of unions, and meets are interiors of intersections. By Hausdorffness, crowdedness and $\pi$-regularity, each nonempty open set contains two nonempty open sets whose closures are disjoint and lie inside it. Taking interiors of these closures gives regular open sets. In particular, $B$ is atomless. A partition of $B$ means a maximal antichain of nonzero elements. A solution of a list of partitions is a nonzero element lying below a member of each partition; solutions are dense if there is one below every nonzero element. Density of solutions for lists of given lengths and widths passes to intervals of $B$. Indeed, a partition of the interval below $V$ extends to a partition of $B$ of the same width by adjoining the Boolean complement of $V$ to one cell. If solutions are not dense, there is an interval on which the induced list has no solution.

We identify the interval below a nonzero $V\in B$ with $\RO(V)$. Consider a refining sequence $(\R_\alpha)_{\alpha<\sigma}$ of partitions of $\RO(V)$ with no solution, where $\sigma$ is an infinite regular cardinal. Refinement means that each later cell lies in a unique earlier cell. Every open $H\subseteq V$ meets at least two cells on all sufficiently late levels: otherwise it meets only one on every level, and by regular openness and density of the union of each partition it is contained in that cell, giving a solution. Define the exit ordinal
\[
e(x)=\min\bigl(\{\alpha<\sigma:x\notin\bigcup\R_\alpha\}\cup\{\sigma\}\bigr).
\]
If $\sigma>\omega$, the eligible exit ordinals form the set $S^\sigma_\omega=\{\delta<\sigma:\cf\delta=\omega\}$. If $\sigma=\omega$, the only eligible exit ordinal is $\omega$. For each eligible $\delta$, fix a strictly increasing sequence $(\ell_\delta(n))_{n<\omega}$ cofinal in $\delta$ and put $Z_\delta=\{x\in V:e(x)=\delta\}$. For $x\in Z_\delta$, let $R_n(x)$ be the cell at level $\ell_\delta(n)$ containing $x$.

\begin{lemma}[Club of closure points]\label{historyclub}
Let $\sigma$ be an uncountable regular cardinal, $P$ a set of cardinality less than $\sigma$, and $b:(\sigma\times P)^{<\omega}\to\sigma$. There is a club $C\subseteq\sigma$ such that $b(s)<\delta$ whenever $\delta\in C$ and all ordinal coordinates of the finite sequence $s$ are less than $\delta$.
\end{lemma}
\begin{proof}
For each $\gamma<\sigma$ there are fewer than $\sigma$ sequences in $(\gamma\times P)^{<\omega}$. By regularity choose a strict upper bound below $\sigma$ for their $b$-values. Starting above any given ordinal and iterating this bounding operation (also increasing the current ordinal) countably many times yields a limit $\delta<\sigma$ with the required property. At a limit of such closure points, every finite sequence with ordinal coordinates below the limit has all of them below one of the closure points. Thus the set of closure points is closed as well as unbounded.
\end{proof}

\begin{lemma}[Realization of a branch]\label{branchpoint}
Let $\delta$ be one of the eligible exit ordinals, and let a rooted tree of nonempty open subsets of $X$ have root closure contained in an open $H\subseteq V$. Suppose every node has at least two children, their closures are contained in the node, and the children of each node lie in distinct cells of a common partition level below $\delta$. Along each infinite branch the splitting levels are strictly increasing and cofinal in $\delta$. Then for each branch and each choice of one sibling at every split along it, there is a point $x\in H\cap Z_\delta$ in all its nodes such that every neighbourhood of $x$ meets infinitely many of the chosen siblings.
\end{lemma}
\begin{proof}
For a branch choose one sibling $B_n$ of its next node at each depth $n$. The siblings are pairwise disjoint nonempty open sets in $X$. By feeble compactness the family is not locally finite; hence there is a point
\[
x\in\bigcap_{m<\omega}\cl_X\bigcup_{n\ge m}B_n.
\]
For any node along the branch, all sufficiently late siblings lie in a later node whose closure is contained in the given node. Thus $x$ belongs to each branch node and to $H$. It belongs to a cell at each level below $\delta$ by refinement and cofinality of the splitting levels. If $\delta<\sigma$ and a cell at level $\delta$ contained $x$, it would refine every cell chosen along the branch and be disjoint from every $B_n$. This open neighbourhood of $x$ would contradict the displayed condition. Consequently $e(x)=\delta$, also when $\delta=\sigma=\omega$. The displayed condition proves the assertion about siblings.
\end{proof}

\begin{definition}[Splitting rules]\label{rules}
Before the splitting level is chosen, a rule at a node $G$ selects an open set $G^*\subseteq G$ and a threshold below $\sigma$. At each level above the threshold it specifies two distinct cells meeting $G^*$ and two open children whose closures lie in the respective intersections with $G^*$. A rule may depend on the entire finite history of rule indices, splitting levels and binary choices. Fix these choices for every legal history. The ordinary rule takes $G^*=G$ and chooses any two distinct cells meeting $G$, with children obtained by $\pi$-regularity.
\end{definition}

\begin{lemma}[Branch realization on a prescribed ladder]\label{branch}
Fix an open $H\subseteq V$ and a family of splitting rules as in Definition~\ref{rules}, indexed by a nonempty set $P$ with $|P|<\sigma$ if $\sigma>\omega$. If $\sigma>\omega$, there is a club $C\subseteq\sigma$ such that for every $\delta\in C\cap S^\sigma_\omega$ all the rules are available at arbitrarily late levels of the prescribed ladder, at every node reached by a finite history using only ladder levels. For $\sigma=\omega$ each rule is available at all sufficiently late levels of the ladder for $\omega$. In particular, one can construct a binary tree of open sets with root closure in $H$, choosing the two children of each node by any of these rules at sufficiently late ladder levels. If levels increase along branches and are cofinal in $\delta$, every branch is realized as in Lemma~\ref{branchpoint}. One can also retain a binary subtree by following finitely many additional choices between successive retained splits, provided the retained splitting levels remain cofinal in $\delta$.
\end{lemma}
\begin{proof}
Choose the root with closure inside $H$. Generate all legal finite histories by recursion on their length. A step is determined by the rule index, the splitting level and the binary choice. For every history and each possible next rule fix a threshold, as allowed by Definition~\ref{rules}. If $\sigma>\omega$, take the supremum of these thresholds plus one over all rules at a given history; it is below $\sigma$. Encode the histories as finite sequences in $\sigma\times(P\times\{0,1\})$, assigning the value zero to illegal histories, and apply Lemma~\ref{historyclub} to the resulting function. At a closure point $\delta$ of countable cofinality, every threshold at a history using levels below $\delta$ is below $\delta$. A sufficiently late ladder level therefore allows the required split. For $\sigma=\omega$ all individual thresholds are finite, so the same argument needs no club. At depth $n$, levels may additionally be required to exceed the $n$th ladder level, ensuring cofinality.

At retained splits after following extra finite choices, the closures of the selected descendants still lie in the appropriate intersections, and their cells remain distinct at the level of the retained split. Lemma~\ref{branchpoint} applies to the resulting tree.
\end{proof}

An observation on a ladder is an assignment of a function (or a countable family of functions) on the cells at each ladder level. An open set fixes the observation if each of these functions is constant on the cells at its level that meet the open set. The observation is locally fixed at a point if some open neighbourhood in $V$ fixes it. A ladder level permits a split in an open set if some function at that level takes distinct values on two cells meeting the set. If only finitely many levels permit splits in an open set $G$, the observation is locally fixed at every $x\in G\cap Z_\delta$: intersect $G$ with the finitely many corresponding cells containing $x$.

For any fixed observation, the map from a realized branch to the sequence of observed values is continuous into the countable product of the discrete value sets, since each coordinate is determined by a finite initial segment of the branch. If the observation distinguishes the two cells at each retained split, this map is injective. The observation is then not locally fixed at any realized point, since each neighbourhood meets siblings at arbitrarily late splits by Lemma~\ref{branchpoint}.

\begin{corollary}\label{high}
A refining sequence of partitions of an interval of $B$ without a solution cannot have regular height $\sigma\ge\cc$.
\end{corollary}
\begin{proof}
By Lemma~\ref{branch}, for every nonempty open $H\subseteq V$, $e[H]$ contains the intersection of some club in $\sigma$ with $S^\sigma_\omega$. By Solovay's stationary set partition theorem \cite[Theorem 8.10]{Jech}, $S^\sigma_\omega$ splits into $\sigma$ disjoint stationary sets. Their inverse images under $e$ are dense, contradicting the choice of $U$.
\end{proof}

\section{Colourings and local projection indices}\label{sec:colours}

For a discrete alphabet $A$ and a nonzero cardinal $\nu$, let $\Q_\nu(A)$ denote the existence of at most $\nu$ maps $A^\omega\to\cc$ such that on every homeomorphic copy of the Cantor set at least one of the maps takes every value below $\cc$. Write $\Phi(A)$ for $\Q_1(A)$. We may replace an alphabet by its cardinality. These properties pass to smaller alphabets. If $|A|\le\cc$, then $\Phi(A)$ holds: there are at most $\cc$ Cantor copies, since each is closed and determined by a countable dense subset of $A^\omega$. Enumerate the pairs consisting of a copy and a colour in order type at most $\cc$ and choose a fresh point of the copy for each pair.

A family $(p_i:M\to A)_{i<\theta}$ is refining if $p_i$ factors through $p_j$ whenever $i<j$. It separates pairs if distinct elements of $M$ have distinct images for some $i$. Separation then persists at later indices.

\begin{lemma}[The first projection that is not locally fixed]\label{first}
Label the cells at each level of a refining sequence as in Section~\ref{sec:partitions} injectively in $M$. Let $(p_i:M\to A)_{i<\theta}$ be a refining family that separates pairs, where $\theta$ is uncountable and regular. If $\Q_\nu(A)$ holds, then there is a family of at most $\nu$ colourings of $V$ into $\cc$ such that on each nonempty open subset of $V$ some member of the family takes all colours.
\end{lemma}
\begin{proof}
For each eligible $\delta$, let $P_i$ be the observation $R\mapsto p_i(m(R))$ on its ladder, where $m(R)$ is the label of the cell $R$. For $x\in Z_\delta$ put
\[
\begin{aligned} a(x)&=\min\{i<\theta:P_i\text{ is not locally fixed at }x\},\\ w(x)&=(p_{a(x)}(m(R_n(x))))_{n<\omega}.\end{aligned}
\]
If the minimum is undefined, or the point lies outside all $Z_\delta$, choose an arbitrary word. This defines $w:V\to A^\omega$ before any open set is chosen.

Fix a nonempty open $H\subseteq V$. Apply Lemma~\ref{branch} inside $H$ with the rule that, at each available level, selects two cells meeting the node and distinguished at the least possible projection index. Fix a ladder supplied by the lemma. For each node $G$ put
\[
t(G)=\min\{i<\theta:\text{infinitely many ladder levels permit a split by }P_i\text{ in }G\}.
\]
This exists: choose a pair at every sufficiently late level and use regularity of $\theta$ to bound the countably many separating indices. The value $t(G)$ does not decrease under restriction. At depth $n$ split at a ladder level later than the previous one and at least the $n$th ladder level, using a pair distinguished by $P_{t(G)}$. The fixed rule of least separating index at that level provides such a pair, since refinement makes separation persist at every larger index. For a realized branch point $x_z$ set $i_z=\sup_n t(G_{z\restr n})<\theta$. For every $j<i_z$ some branch node has $t(G)>j$, so $P_j$ is locally fixed at $x_z$. On the other hand $P_{i_z}$ distinguishes all retained splits and is not locally fixed there. Thus $a(x_z)=i_z$.

There is a Cantor set of branches on which $i_z$ is constant. Indeed, for a node $s$ write $u(s)=\sup\{t(G_v):v\supseteq s\}$, including $s$ itself. Choose $s_0$ for which $u(s_0)=\eta$ is least possible. For every descendant $s$ of $s_0$, minimality and inclusion of the sets of descendants give $u(s)=\eta$. If $t(G_s)=\eta$ for some descendant, monotonicity of $t$ makes $i_z=\eta$ on its full binary subtree. Otherwise $\eta$ is a limit of countably many values and we fix a strictly increasing sequence cofinal in $\eta$. Starting at $s_0$, after the two immediate successors of each selected node extend each successor to a finite descendant with $t$ exceeding the next threshold, which is possible because its $u$-value is $\eta$. The map sending a binary sequence to the union of the selected finite nodes is continuous (each finite selected node is fixed by finitely many digits) and injective (the immediate successors at each retained split are distinct). Its compact image in $2^\omega$ is a Cantor copy. Every such branch has $i_z=\eta$ by cofinality of the thresholds and the upper bound $\eta$. On it, $z\mapsto w(x_z)$ is a continuous injection, since it is read using the fixed projection $p_\eta$, which distinguishes each retained split. Its image is therefore a Cantor copy in $A^\omega$. Composing $w$ with the colourings witnessing $\Q_\nu(A)$ proves the assertion.
\end{proof}

Lemma~\ref{first} allows the constant family of identity maps. We write $\sepstar(M)$ if, for some uncountable regular $h$, there is a refining family $(p_i:M\to\cc)_{i<h}$ separating pairs. For example, one can take the level projections when the letters in $M$ are coded by distinct branches of height $h$ in a tree of size at most $\cc$. Applying the projections coordinatewise and using $\cc^\omega=\cc$ gives $\sepstar(M^\omega)$ with the same $h$.

\begin{lemma}\label{alphabetglue}
If $\cf L>\omega$ and $\Q_\nu(b)$ holds for every infinite $b<L$, then $\Q_\nu(L)$ holds. Also, $\Phi(A)$ implies $\Phi(|A|^\omega)$.
\end{lemma}
\begin{proof}
Cover $L$ by an increasing sequence of infinite initial segments of cardinality less than $L$. Each word belongs to the power of some initial segment. Colour it by the family of maps for the first such segment, using the same index set of size $\nu$ for all families and repeating maps when necessary. In a Cantor copy only countably many letters occur, since the projection onto each discrete coordinate is finite. Each such letter has a first initial segment containing it. The restrictions of the increasing initial segments to this countable set can therefore change at only countably many stages (including unions at limit stages), so the intersections of the copy with their powers form an increasing family of only countably many distinct closed subsets. Their successive differences (each closed set minus the union of its strictly smaller predecessors) form a countable Borel partition of the copy. One piece is uncountable and contains a Cantor copy, by the perfect set theorem for Borel sets \cite{Kechris}. On this smaller copy the same first segment is used. This proves the first assertion. For the second, identify each letter of an alphabet of size $|A|^\omega$ with an $\omega$-sequence in $A$. Unfolding the resulting double sequence gives a continuous injection into $A^\omega$, taking Cantor copies to Cantor copies.
\end{proof}

\begin{lemma}[Rank colourings]\label{ranks}
Suppose $p_i:M\to\cc$ for $i<\nu$, and every countable subset of $M$ is mapped injectively by some $p_i$. Then $\Q_\nu(M)$ holds. Moreover $\Phi(M)$ holds if either $\nu<\chi$, or $\chi<\nu<\cc$, $\nu$ is regular and the family is refining.
\end{lemma}
\begin{proof}
The first assertion follows from $\Phi(\cc)$ by coordinatewise projection, since a Cantor copy uses only countably many letters.

Let $T=\cc^\omega$ with the product of discrete topologies, and let $\mathcal F$ be the family of continuous maps $\C\to T$. There are at most $\cc$ such maps, as they are determined by a countable dense set. On the disjoint union $\C\sqcup T\sqcup\mathcal F$ introduce the evaluation operation $(f,z)\mapsto f(z)$ and inverse evaluation $(f,f(z))\mapsto z$ for injective $f$. In the refining case write $p_i=d_{ij}p_j$ for $i<j$ (extend the factoring map to all of $\cc$) and also include $f\mapsto d_{ij}^\omega\circ f$. Complete partial operations by arbitrary constants.

Enumerate this union in order type $\cc$. At each stage $\alpha<\cc$ take the union of the preceding stages, add the next enumerated element and a point of $\C$ outside that union, and close under all the operations. In either of the two cases under consideration $\nu<\cc$. There are at most $\max(\aleph_0,|\nu|)$ operations, all of finite arity. The stage is the closure of at most $2|\alpha+1|$ enumerated and selected generators under these operations, since closing a union of earlier closures introduces no further generators. Counting finite terms gives a bound $\max(\aleph_0,|\alpha|,|\nu|)<\cc$, including at limit stages, without invoking regularity of $\cc$. The same bound for the union before adding the new point ensures its existence. If $r$ is the rank of first appearance, $r[\C]=\cc$ and the rank of an operation's value is at most the maximum rank of its arguments.

For $y\in M^\omega$ put $R(y)=\sup_{i<\nu}r(p_i^\omega(y))$, replacing $\cc$ by $0$ if necessary. Let $e:\C\to M^\omega$ parametrize a Cantor copy and $f_i=p_i^\omega\circ e$. The ranks $r(f_i)$ are bounded below $\cc$: if $\nu<\chi$ this is immediate; in the other case they are nondecreasing by the factoring operations, and cofinality would be witnessed by $\chi<\nu$ indices bounded in the regular cardinal $\nu$, a contradiction. For $z$ with rank above the common bound, evaluation gives $r(f_i(z))\le r(z)$ for each $i$. Some $f_i$ is injective, so inverse evaluation gives equality for that $i$. Thus $R(e(z))=r(z)$. Compose $R$ with a map $\cc\to\cc$ whose fibres all have size $\cc$, hence are unbounded. Every Cantor copy receives every colour.
\end{proof}
In a refining family separating pairs, a single projection separates all pairs from any given countable set of letters if the index cardinal $h$ is regular and uncountable. Indeed, the countably many separating indices have a common upper bound below $h$. Thus $\sepstar(M)$ implies $\Phi(M)$ whenever its witnessing index cardinal satisfies $h<\cc$ and $h\ne\chi$.

\section{Cardinal-arithmetic ingredients}\label{sec:pcf}

We record the precise consequences of Shelah's results needed below. An infinite cardinal $d$ is a first exponent if $2^u<2^d$ for every infinite $u<d$. We write $2^{<d}=\sup_{u<d}2^u$.

For a singular cardinal $s$, the pseudopower $\pp_d(s)$ is used with the convention of \cite[Section 1.4]{Eisworth}: $\pp_d(s)=\pp_{\Gamma(d^+,\omega)}(s)$ (in the range $\cf s\le d<s$). To recall the notation, a progressive set $A\subseteq s\cap\mathrm{Reg}$ satisfies $|A|<\min A$. For infinite regular $\sigma<\theta\le s$ with $\sigma\le\cf s<\theta$, $\pp_{\Gamma(\theta,\sigma)}(s)$ is the supremum of the regular cardinals represented as $\operatorname{tcf}(\prod A/J)=\max\operatorname{pcf}(A)$, where $A$ is progressive and cofinal in $s$, $|A|<\theta$, and $J$ is a proper $\sigma$-complete ideal on $A$ containing all bounded subsets of $A$. Here $f<_J g$ means $\{a\in A:f(a)\ge g(a)\}\in J$; true cofinality is the length of a strictly increasing cofinal sequence in the reduced product. The set $\operatorname{pcf}(A)$ consists of the possible true cofinalities of products modulo ultrafilters on $A$. In Lemma~\ref{power} we use monotonicity in the completeness requirement and the upper bound for the covering number.

\begin{proposition}[{Shelah \cite[Lemma 3.3 and Claim 3.4]{Shelah}}]\label{shelah}
The following statements hold.
\begin{enumerate}
\item For every uncountable regular first exponent $d$, at least one of the following alternatives holds.
\begin{enumerate}
\item[(A)] For each regular $v\le 2^d$ there is a tree of size at most $d$ with at least $v$ branches of height $d$.
\item[(B)] There is a cardinal $\mu$ of cofinality $d$ in the interval $(d,2^{<d}]$ with the following properties. For every regular $v\le 2^d$ there is a tree of height $d$ with levels of size less than $\mu$ and at least $v$ branches. For each $d<s<\mu$ there is a tree of size $d$ with at least $s$ branches of a common height. Finally, $\pp_d(s)<\mu$ whenever $d<s<\mu$ and $\cf s\le d$.
\end{enumerate}
\item If $d$ is singular and $d<2^{<d}<2^d$, then for each regular $d<v<2^{<d}$ there is a tree of size less than $d$ with at least $v$ branches of a common height. There is also a regular $h>d$ such that for every regular $v\le2^d$ there is a tree of size at most $d^{\cf d}$ with at least $v$ branches of height $h$.
\item Let $d_0$ be infinite and $d_{n+1}=\min\{u:2^u>2^{d_n}\}$. If $\sum_{n<\omega}d_n<2^{d_0}$, then for infinitely many $n$ there is a cardinal $d_n\le\mu_n<d_{n+1}$ such that for every regular $v\le2^{d_n}$ there is a tree of size $\mu_n$ with at least $v$ branches of height $d_n$.
\end{enumerate}
\end{proposition}
\begin{proof}
For (1), specialize \cite[Lemma 3.3, pp.~76--78]{Shelah} to $\lambda=\kappa=d$ in the notation of that lemma. Since $d$ is a first exponent and $\cf(2^d)>d$ by K\"onig's theorem, we have $2^{<d}<2^d$. Thus the second case of that proof applies. The alternative (A) there is exactly (A) here. If (A) fails, the second case of the proof gives (B). Its clauses $(\alpha)$ and $(\gamma)$ give $d<\mu\le2^{<d}$ and $\cf\mu=d$, and $(\alpha)$ gives the asserted strict bound on $\pp_d(s)$ for singular $s$ in the indicated range. Clause $(\alpha)'$ supplies the trees with $\cf\mu=d$ levels and levels of size less than $\mu$; the two footnotes on p.~77 explicitly allow any regular $v\le2^d$ in the specialization $\lambda=\kappa$. Clause $(\beta)$ supplies the smaller trees with branches of common height.

Parts (2) and (3) follow from \cite[Claim~3.4(3) and (1), p.~78]{Shelah}, respectively. We shall also use the regularity of each $d_{n+1}$. If $u=d_{n+1}$ were singular, then $2^u=(2^{<u})^{\cf u}=2^{\max(d_n,\cf u)}=2^{d_n}$, since $\max(d_n,\cf u)<u$. The identity used here follows by restricting subsets of $u$ to a sequence of smaller initial segments cofinal in $u$; the reverse inequality follows by coding a $\cf u$-sequence of subsets of smaller ordinals as a subset of $u\times\cf u$. A tree with branches of common limit height may be restricted to a cofinal set of levels without losing distinct branches.
\end{proof}

\begin{lemma}\label{power}
If $d<\cc$ and case (B) of Proposition~\ref{shelah}(1) holds, then for every infinite $t<d$,
\[
\mu^t=\max(\mu^\omega,2^t).
\]
\end{lemma}
\begin{proof}
For each cardinal $s<\mu$, by induction construct a family of at most $\mu$ subsets of $s$ of size at most $d$ such that every subset of $s$ of size at most $d$ is covered by countably many members. This is immediate for $s\le d$. When $\cf s>d$ use families on smaller initial segments, since each required set is bounded. When $\cf s=\omega$ cover $s$ by countably many smaller initial segments and use their families.

For $d<s<\mu$ and $\omega_1\le\cf s\le d$, $s$ is singular and $d^+<s$. Shelah's cov-versus-pp theorem, in the formulation of Eisworth \cite[Theorem 1.5.1]{Eisworth}, gives
\[
\cov(s,s,d^+,\omega_1)\le\pp_{\Gamma(d^+,\omega_1)}(s)\le\pp_d(s)<\mu.
\]
The first inequality is one direction of the cited equality. The second follows by dropping the countable completeness requirement on the ideal. The last bound is part of (B). By the definition of $\cov(s,s,d^+,\omega_1)$, there is a family of fewer than $\mu$ subsets of $s$, each of size less than $s$, such that each subset of $s$ of size at most $d$ is covered by countably many members. Apply the induction hypothesis inside each member. The resulting families together have size at most $\mu$, and a countable union of countable covers is countable.

Every function $t\to\mu$ has bounded range, since $t<\cf\mu=d$. Taking the families for all smaller initial segments gives at most $\mu$ blocks of size at most $d$, and any such range is covered by a countable union of blocks. There are at most $\mu^\omega$ choices of the blocks and at most $d^t\le\cc^t=2^t$ functions with range in their union. The reverse inequality is immediate.
\end{proof}

\begin{lemma}\label{jump}
Let $\omega<b<\cc$ be a first exponent.
\begin{enumerate}
\item If $\cf b>\omega$, then $\Q_b(2^b)$ holds; if also $b<\chi$, then $\Phi(2^b)$ holds.
\item If $\cf b=\omega$, then $\sepstar(2^b)$ holds; if $\cc$ is singular, then $\Q_\chi(2^b)$ holds.
\end{enumerate}
\end{lemma}
\begin{proof}
Consider the property of having at most $b$ maps into $\cc$, one of which is injective on any prescribed countable set of letters. It holds for alphabets of size at most $\cc$ and for the branches of any common height in a tree of size at most $b$. Indeed, if the height has countable cofinality or a last level there are at most $\cc$ branches; otherwise read the nodes along a cofinal sequence of levels, coding nodes in $\cc$. More generally, if the height has uncountable cofinality at most $b$ and its cofinal levels have the property, so do the branches: choose a level after all pairwise divergences of the countable set of branches and then separate the corresponding nodes. At most $b\cdot b=b$ maps suffice.

For regular $b$, apply Proposition~\ref{shelah}(1). In (A) the property holds for each successor cardinal $v\le2^b$. In (B) first obtain it for all sizes less than $\mu$ using the trees of size $b$, then for each successor $v\le2^b$ using the levels of size less than $\mu$. Lemma~\ref{ranks} yields the required colourings; if $2^b$ is a limit cardinal, use Lemma~\ref{alphabetglue}, since $\cf(2^b)>b$.

For singular $b$, $L=2^{<b}$ is not attained: otherwise $2^b=(2^{<b})^{\cf b}=2^{\max(u,\cf b)}<2^b$ for some $u<b$. We have $b<\cc\le L<2^b$, where the strict upper bound follows from K\"onig's theorem and nonattainment. By Proposition~\ref{shelah}(2), every alphabet of size less than $L$ has the property (pass to a successor cardinal below $L$ if needed). If $\cf b>\omega$, apply the observation about cofinal levels to the full binary tree of height $b$, and then apply Lemma~\ref{ranks}.

If $\cf b=\omega$, then $L^\omega=2^b$. Use Proposition~\ref{shelah}(2) with $v=L^+$: there is a tree of regular height $h>b$, size at most $b^\omega=\cc$, with at least $L^+$ branches. This gives $\sepstar(L)$ and hence $\sepstar(L^\omega)$. If $\cc$ is singular, then $h<\cc$ by regularity of $h$. For $h\ne\chi$ use Lemma~\ref{ranks} to obtain $\Phi(2^b)$; for $h=\chi$ use the $\chi$ projections directly to get $\Q_\chi(2^b)$.
\end{proof}

\begin{lemma}\label{lower}
For every uncountable cardinal $s\le\cc$, put $D_s=2^{<s}$.
\begin{enumerate}
\item If $D_s$ is not attained, $\Phi(2^u)$ holds for all infinite $u<s$. If in addition $\cf s>\omega$, then $\Phi(D_s)$ holds.
\item If $s\le\chi$, then either $\Phi(D_s)$ or $\sepstar(D_s)$ holds.
\item If $\chi<s<\cc$, there is $\nu<s$ with $\Q_\nu(D_s)$.
\end{enumerate}
\end{lemma}
\begin{proof}
For (1), only $2^u>\cc$ needs consideration. Choose $d_0<s$ with $2^{d_0}>2^u$, and iterate the first jumps of Proposition~\ref{shelah}(3). Nonattainment ensures that every $d_n<s$, so $\sum_n d_n\le\cc<2^{d_0}$. Choose a suitable $n>0$ with $d_n\ne\chi$. Applying that proposition with $v=(2^u)^+$ gives a tree of size less than $d_{n+1}\le\cc$ and uncountable regular height $d_n<\cc$, with at least $2^u$ branches. Its projections give $\Phi(2^u)$ by Lemma~\ref{ranks}. If $\cf s>\omega$, then $\cf D_s=\cf s$ by nonattainment and monotonicity, and Lemma~\ref{alphabetglue} gives $\Phi(D_s)$.

For (2), when the supremum is not attained and $\cf s=\omega$, necessarily $s<\chi$. Nonattainment implies $2^{<s}<2^s$ by K\"onig's theorem, and $s$ is a first exponent. Apply Lemma~\ref{jump}(2) to $2^s$ and restrict to $D_s$. For nonattainment with uncountable cofinality use (1). For (3), the only nonattainment case not covered by (1) again has $\cf s=\omega$ and uses Lemma~\ref{jump}(2), since $\chi<s<\cc$ implies that $\cc$ is singular. Finally, if $D_s$ is attained, take its first exponent $b<s$. If $b=\omega$, use $\Phi(\cc)$; otherwise apply Lemma~\ref{jump}. In (2) with uncountable cofinality of $b$ we have $b<\chi$, and in (3) all the resulting index bounds are less than $s$.
\end{proof}

\section{The first failing length and width}\label{sec:width}

Let $\tau$ be the least infinite cardinal for which some list of $\tau$ partitions of $B$ fails to have dense solutions. Such a cardinal exists because the list of all two-element partitions of the atomless algebra $B$ has no solution. Finite lists always have dense solutions.

Fix a list witnessing the failure at $\tau$ and restrict it to an interval on which it has no solution. Each sublist of size less than $\tau$ has dense solutions, so the nonzero meets obtained by choosing one cell from each partition of the sublist form a partition of the interval. If $\tau$ were singular, we could split the list into $\cf\tau$ smaller sublists. By minimality, their common-refinement partitions would have a common solution, solving the original list on this interval. Thus $\tau$ is regular. Taking the common refinements of the proper initial segments gives a refining sequence of height $\tau$ without a solution. Corollary~\ref{high} implies
\begin{equation}\label{eq:tau}
\tau<\cc.
\end{equation}

Two consequences of minimality will be useful. In any interval of $B$, the union of fewer than $\tau$ nowhere dense sets is nowhere dense: for each such set choose a maximal disjoint family of regular open sets disjoint from its closure, and solve the resulting list densely. Also, on no interval $V$ can there be fewer than $\tau$ colourings into $\cc$ such that at least one of them takes all colours on each open test. Indeed, for each colouring the open sets omitting some colour are dense in the inclusion order, since otherwise there would be a $\cc$-resolvable open set. Choose a partition of such sets for each colouring and solve the list. The resulting solution omits a colour for every colouring.

The width of a partition is its cardinality. Write $(t,b)$ for the assertion that every list of at most $t$ partitions of $B$ of width at most $b$ has dense solutions. For infinite $t$, $(t,2)$ implies $(t,2^t)$: code the cells of each partition by binary words of length $t$, and use the binary partitions formed by grouping cells according to their bits. There are at most $t\cdot t=t$ of these partitions. A solution meets at most one original cell in each row and is contained in it.

\begin{lemma}[The boundary case]\label{boundary}
Suppose $\tau>\omega$ and $(\tau,2)$ holds. Let $J=S^\tau_\omega$ and assume $\Phi(A)$. Consider a refining sequence on $V$ of regular height $\sigma>\tau$ with no solution. Label the cells of each level injectively in $M$. There is no family $(q_i:M\to A)_{i\in J}$ such that for every distinct $x,y\in M$ there is a club $C\subseteq\tau$ with $q_i(x)\ne q_i(y)$ for all $i\in J\cap C$.
\end{lemma}
\begin{proof}
Suppose such a family exists. Choose $g:A^\omega\to\cc\times\cc$ taking every ordered pair on every Cantor copy. On $Z=\bigcup_\delta Z_\delta$ put
\[
v_i(x)=g\bigl((q_i(m(R_n(x))))_{n<\omega}\bigr)=(v_i^0(x),v_i^1(x)).
\]
For every $i\in J$, the open sets on which $v_i^0$ omits a colour are dense in the inclusion order (otherwise the corresponding disjoint colour classes in $Z$ would be dense in some open set). For each $\xi<\cc$ take the open complement of the closure of $(v_i^0)^{-1}(\xi)$ in $V$. Their regularizations have join $1$. Well-order these regular open sets by $\xi$, subtract from each the join of all earlier ones, and discard zeros. The resulting partition has width at most $\cc$; the join is still $1$ by transfinite induction on initial segments. On each resulting cell the relevant colour class is nowhere dense: the original open complement is dense in its regularization. Since $(\tau,2)$ implies $(\tau,2^\tau)$, there is a common solution $V_0$ of these partitions for all $i\in J$. Choose colours $\xi_i<\cc$ so that
\[
D_i=\{x\in V_0\cap Z:v_i^0(x)=\xi_i\},\qquad F_i=\cl_{V_0}D_i
\]
are nowhere dense in $V_0$. Colour every point of $\bigcup_{i\in J}D_i$ by $v_j^1(x)$, where $j$ is the least index with $x\in D_j$, and extend the colouring arbitrarily to $V_0$. 

Fix an open test $H\subseteq V_0$. In the finite-history construction of Lemma~\ref{branch}, use rules parametrized by $\beta<\tau$: first shrink the current node to a nonempty open set avoiding $\bigcup_{i\in J\cap\beta}F_i$, then select any pair of distinct cells at the chosen level and choose children with closures inside the intersections. The preliminary shrinkings exist by minimality of $\tau$. Choose them before the level is specified, and include their thresholds in the club construction of Lemma~\ref{branch}. There are fewer than $\sigma$ rules because $\tau<\sigma$, so a ladder can be chosen on which every such shrinking permits arbitrarily late splits.

For each finite history on this ladder ending with a choice of a pair of cells, choose a club in $\tau$ on which the pair of labels is separated at indices in $J$. For each $\gamma<\tau$ there are fewer than $\tau$ histories whose rule parameters are at most $\gamma$, since the ladder is countable. Intersect their clubs, take the diagonal intersection of these clubs over $\gamma<\tau$, and choose $i_*\in J$ in the resulting club. Thus every pair chosen using only parameters less than $i_*$ is separated by $q_{i_*}$.

At depth $n$ use a parameter $\beta_n$ from a strictly increasing sequence cofinal in $i_*$, splitting sufficiently late on the ladder. By Lemma~\ref{branch}, the points $x_z$ of the resulting branches avoid every $F_i$ with $i<i_*$, $i\in J$, because they belong to the children chosen after the corresponding shrinking. The words read with $q_{i_*}$ give a Cantor copy in $A^\omega$. For each $\zeta<\cc$, some realized point has $v_{i_*}(x_z)=(\xi_{i_*},\zeta)$. That point belongs to $D_{i_*}$ and to no earlier $D_i$, so it has colour $\zeta$. As $H$ was arbitrary, $V_0$ is $\cc$-resolvable, a contradiction.
\end{proof}

\begin{proposition}[Width bounds]\label{limits}
Let $(\R_\alpha)_{\alpha<\sigma}$ be a refining sequence of partitions of an interval of $B$. It has a solution in each of the following cases.
\begin{enumerate}
\item Every level has width at most $2^{<\tau}$.
\item $(\tau,2)$ holds, $\sigma$ is a regular cardinal greater than $\tau$, and every level has width at most $2^\tau$.
\end{enumerate}
\end{proposition}
\begin{proof}
Suppose the sequence has no solution. Then $\sigma$ is a nonzero limit ordinal, since any cell of a last level would be a solution. In (1) we may restrict to a cofinal set of levels of order type $\cf\sigma$, as a solution on these levels would solve the whole sequence. Thus we may assume in both cases that $\sigma$ is an infinite regular cardinal. If $\tau=\omega$, both width bounds are at most $\cc$, so $\Phi(\cc)$ and Lemma~\ref{first} give a contradiction. Let $\tau>\omega$. For (1), first suppose $\tau\le\chi$. By Lemma~\ref{lower}(2), either $\Phi(D_\tau)$ or $\sepstar(D_\tau)$ holds. In the first case use identity projections in Lemma~\ref{first}, and in the second use the projections into $\cc$ together with $\Phi(\cc)$. If $\tau>\chi$, Lemma~\ref{lower}(3) gives $\Q_\nu(D_\tau)$ for some $\nu<\tau$, and we again use identity projections. In each case Lemma~\ref{first} contradicts the preceding observation about fewer than $\tau$ colourings.

For (2), if $\tau<\chi$, use $2^\tau\le D_\chi$ and apply Lemma~\ref{lower}(2) with $s=\chi$ as in (1). Suppose $\tau\ge\chi$. Label the cells at each level by distinct binary words of length $\tau$ and let $p_i$ read the prefix of length $i<\tau$, coded in $D_\tau$. These projections refine one another and separate pairs. If $\tau>\chi$, apply Lemma~\ref{first} with $\Q_\nu(D_\tau)$ for $\nu<\tau$ as above. If $\tau=\chi$ and $\Phi(D_\tau)$ holds, use the same lemma with one colouring.

There remains the case $\tau=\chi$ and $\neg\Phi(D_\tau)$. By Lemma~\ref{lower}(2), $\sepstar(D_\tau)$ holds. The proof of that lemma supplies a regular index cardinal $h\le\cc$. Since $\cf\cc=\tau<\cc$, we have $h<\cc$. Lemma~\ref{ranks} now forces $h=\chi$, as otherwise $\Phi(D_\tau)$ would hold. Denote its projections by $r_j:D_\tau\to\cc$ for $j<\tau$. For $i\in S^\tau_\omega$ fix a strictly increasing cofinal sequence $(u_i(n))_{n<\omega}$ in $i$ and define
\[
q_i(x)=\bigl(r_{u_i(m)}(p_{u_i(n)}(x))\bigr)_{(n,m)\in\omega^2}\in A=\cc^{\omega\times\omega}.
\]
The alphabet $A$ has cardinality $\cc$. For distinct words $x,y$, choose $k<\tau$ beyond which $p_l(x)\ne p_l(y)$, and for each $l\ge k$ choose a separating index $f(l)<\tau$ for these images under the $r_j$. On the club of limit ordinals $i>k$ closed under $f$, when $\cf i=\omega$, choose first $n$ with $u_i(n)\ge k$ and then $m$ with $u_i(m)\ge f(u_i(n))$. The corresponding coordinate distinguishes $x$ and $y$. Apply Lemma~\ref{boundary}.
\end{proof}

It follows that $(\tau,2)$ holds. Otherwise, on an interval where a binary list of length $\tau$ has no solution, the common refinements of its proper initial segments would give a refining sequence of height $\tau$ without a solution and of width at most $2^{<\tau}$, contrary to Proposition~\ref{limits}(1). Hence $(\tau,2^\tau)$ holds as well.

Let $\kappa$ be the least width for which $(\tau,\kappa)$ fails. Restrict a witnessing list of $\tau$ partitions to an interval $V$ where it has no solution. Label the cells in each row injectively in $\kappa$. Minimality gives
\begin{equation}\label{eq:kappa}
\kappa>2^\tau\ge\cc,\qquad a^\tau<\kappa\quad(\omega\le a<\kappa).
\end{equation}
Indeed, if $a^\tau\ge\kappa$, code the labels by words in $a^\tau$. Group the cells by each coordinate of their labels, obtaining at most $\tau$ partitions of width $a$. Their common solution would solve the original list.

\begin{lemma}[From coding trees to partitions]\label{coding}
If the labels in $\kappa$ can be embedded into the branches of a tree of regular infinite height $\sigma$, with $b_\alpha<\kappa$ nodes at level $\alpha<\sigma$, there is a refining sequence of partitions on $V$ of height $\sigma$ and width at most $b_\alpha^\tau$ at level $\alpha$, with no solution.
\end{lemma}
\begin{proof}
At level $\alpha$ group each original row by the node of the code, taking Boolean joins within each group. The resulting $\tau$ partitions have dense solutions by minimality of $\kappa$. The nonzero meets of choices of one cell from each row constitute a partition of width at most $b_\alpha^\tau$. These partitions refine as $\alpha$ increases. A solution would meet at most one original cell in each row, since distinct labels diverge at some level, hence would solve the original list.
\end{proof}

In particular, Corollary~\ref{high} prohibits such coding trees of regular height at least $\cc$. Apply Lemma~\ref{coding} to the refining partitions of $\kappa$ into initial singleton blocks and a remaining tail, with thresholds cofinal in $\kappa$. We obtain $\cf\kappa<\cc$, so $\kappa$ is singular, and $\cf\kappa\ge\tau$ by minimality of $\tau$. If $\cf\kappa>\tau$, first partition the labels into $\cf\kappa$ bounded pieces and solve the $\tau$ grouped rows on some nonzero interval. The union of the $\tau$ selected bounded pieces is bounded in $\kappa$. On this interval the original rows have a common width bound less than $\kappa$, contradicting minimality. Hence
\begin{equation}\label{eq:cfk}
\cf\kappa=\tau.
\end{equation}

Put $d=\min\{s\ge\omega:2^s\ge\kappa\}$. By \eqref{eq:kappa}, \eqref{eq:cfk} and K\"onig's theorem,
\begin{equation}\label{eq:d}
\tau<d\le\kappa,\qquad 2^{<d}\le\kappa<2^d.
\end{equation}
Indeed, $\kappa=2^d$ would imply $\cf\kappa>d>\tau$, contrary to \eqref{eq:cfk}. If $\cf d\ge\cc$, the binary tree of height $d$, restricted to cofinal levels below $d$, would supply a coding tree of regular height $\cf d\ge\cc$ (its level sizes are less than $\kappa$ by minimality of $d$). Thus $\cf d<\cc$.

\begin{lemma}\label{regd}
The cardinal $d$ cannot be regular.
\end{lemma}
\begin{proof}
Suppose it is regular, so $\tau<d<\cc$. If $d\le\chi$, apply Lemma~\ref{coding} to the binary tree of height $d$. Its common-refinement widths are bounded by $2^{<\chi}$: for $\alpha<d$ they are at most $2^{\max(|\alpha|,\tau)}$. Lemma~\ref{lower}(2) for $s=\chi$ and Lemma~\ref{first} give a contradiction.

Suppose $d>\chi$. By \eqref{eq:d}, $d$ is a first exponent. In Proposition~\ref{shelah}(1) use $v=\kappa^+\le2^d$. In case (A) the widths of the partitions supplied by Lemma~\ref{coding} are at most $d^\tau\le2^\tau$, contradicting Proposition~\ref{limits}(2). In case (B), levels of the coding tree have size less than $\mu\le2^{<d}\le\kappa$, and Lemma~\ref{power} bounds the resulting widths by
\begin{equation}\label{eq:muwidth}
\max(\mu^\omega,2^\tau).
\end{equation}
If $\mu^\omega\le2^\tau$, Proposition~\ref{limits}(2) again applies. Otherwise $\mu>2^\tau\ge\cc$. If $\Phi(s)$ holds for every infinite $s<\mu$, Lemma~\ref{alphabetglue}, using $\cf\mu=d>\omega$, gives $\Phi(\mu)$ and $\Phi(\mu^\omega)$, so Lemma~\ref{first} applies.

If not, fix $s_0<\mu$ with $\Phi(s_0)$ false; necessarily $s_0>\cc$. For each $s_0\le s<\mu$, use the tree of size $d$ and at least $s$ branches of common height supplied by case (B). The cofinality $h$ of this height is uncountable, since $d^\omega=\cc<s$, and $h\le d<\cc$. Reading nodes along cofinal levels gives refining projections into $\cc$. If $h\ne\chi$, Lemma~\ref{ranks} would give $\Phi(s)$, hence $\Phi(s_0)$, a contradiction. Consequently for all such $s$ one can take trees restricted to height $\chi$. Choose $d$ many such $s$ cofinal in $\mu$ and take the disjoint sum of the trees, adding the tree index to each node's code. This tree still has size at most $d$, and has at least $\mu$ branches of height $\chi$. Thus $\sepstar(\mu)$ and $\sepstar(\mu^\omega)$ hold. By \eqref{eq:muwidth} and our assumption $\mu^\omega>2^\tau$, Lemma~\ref{first} with alphabet $\cc$ gives the contradiction.
\end{proof}

\begin{lemma}\label{singd}
If $d$ is singular, then $d$ is a strong limit.
\end{lemma}
\begin{proof}
The supremum $2^{<d}$ cannot be attained, for otherwise $2^d=(2^{<d})^{\cf d}=2^{\max(u,\cf d)}<\kappa$ for some $u<d$, contrary to \eqref{eq:d}. If $d$ is not strong limit, choose $u<d$ with $2^u\ge d$. Nonattainment yields $d<2^{<d}<2^d$, and
\[
d^{\cf d}\le2^{\max(u,\cf d)}<\kappa.
\]
Proposition~\ref{shelah}(2) with $v=\kappa^+$ supplies a coding tree of regular height $h>d$, size at most $d^{\cf d}<\kappa$. Lemma~\ref{coding} and Corollary~\ref{high} rule out $h\ge\cc$. Thus $d<h<\cc$, and $d^{\cf d}\le2^{\cf d}$ since $d<\cc$. The resulting widths are at most $2^{\max(\cf d,\tau)}$, where the exponent is less than $d$. Lemma~\ref{lower}(1) and nonattainment of $2^{<d}$ give $\Phi$ for this alphabet, contradicting Lemma~\ref{first}. Thus $d$ is a strong limit.
\end{proof}

\subsection{The strong limit case}

\begin{lemma}[Pruning a tree]\label{prune}
Let a rooted tree of finite sequences have infinitely many immediate successors at each node $s$, say $\nu_s$ successors, and let each node carry a label $g(s)\in I$. If $|I^\omega|<\cf\nu_s$ for all $s$, there is a subtree rooted at some node which retains $\nu_s$ immediate successors at every retained node and in which the label depends only on the level.
\end{lemma}
\begin{proof}
For each $f\in I^\omega$, let $T_f^0$ be the set of nodes whose strict ancestors have the labels prescribed by $f$ at their respective levels in the original tree. Recursively let
\[
T_f^{\alpha+1}=\{s\in T_f^\alpha:|\operatorname{succ}(s)\cap T_f^\alpha|\ge\nu_s\},
\qquad
T_f^\gamma=\bigcap_{\alpha<\gamma}T_f^\alpha
\]
for nonzero limit $\gamma$, where $\operatorname{succ}(s)$ denotes the immediate successors in the original tree. This decreasing sequence stabilizes, since at each strict successor step at least one node is lost. If its stable value is nonempty, choose a retained node as root and recursively retain all its immediate successors in the stable set, and then all their immediate successors there. Each retained node has exactly $\nu_s$ successors. The existence of such a successor forces the node's own label to agree with $f$ at its original level. Hence labels are constant on each level of the new subtree.

Suppose all stable values are empty. For each $s\in T_f^0$ let $r_f(s)$ be the unique ordinal $\alpha$ such that $s\in T_f^\alpha\setminus T_f^{\alpha+1}$; no node first disappears at a limit step. There are fewer than $\nu_s$ children $t\in T_f^0$ with $r_f(t)\ge r_f(s)$, since precisely such children are present in $T_f^{r_f(s)}$ when $s$ is removed. For each node $s$, take the union of these exceptional sets over all $f\in I^\omega$ for which $s\in T_f^0$. This union has size less than $\nu_s$ because $|I^\omega|<\cf\nu_s$. Choose an infinite branch from the original root, avoiding that union at each step. For the actual sequence $f$ of the labels on this branch, all its nodes belong to $T_f^0$, and their deletion ranks strictly decrease along the branch. This contradicts well-foundedness of the ordinals.
\end{proof}

\begin{proposition}[Excluding the strong-limit case]\label{stronglimit}
The cardinal $d$ in \eqref{eq:d} cannot be a strong limit.
\end{proposition}
\begin{proof}
Suppose $d$ is a strong limit. Then $d>\cc$ since $d>\omega$. Put $\sigma=\cf d<\cc$. Apply Lemma~\ref{coding} using binary codes of length $d$ and a cofinal sequence of shorter lengths. Every resulting partition $\R_\alpha$ has width less than $d$, since $d$ is strong limit and $\tau<d$.

For every open $H\subseteq V$, the supremum of the numbers of cells of $\R_\alpha$ meeting $H$ is $d$. Indeed, suppose these numbers are bounded by an infinite $a<d$. Take a nonzero regular open $W\subseteq H$. In each original row, at each level, at most $a$ code nodes correspond to original cells meeting $W$: each such cell meets a common-refinement cell at that level which determines its code node. Consequently there are at most $a^\sigma\le2^{\max(a,\sigma)}<d\le\kappa$ original cells meeting $W$ in each row, a contradiction to minimality of $\kappa$.

Put
\[
w_\alpha=\max\bigl(\cc,\sup_{\gamma\le\alpha}|\R_\gamma|\bigr)<d,
\qquad L_\delta=\sup_{\alpha<\delta}w_\alpha.
\]
For every eligible exit ordinal $\delta$ with $L_\delta>\cc$ a strong limit of countable cofinality, choose a colouring of
\[
Y_\delta=\prod_{n<\omega}\R_{\ell_\delta(n)}
\]
into $\cc$ taking all colours on every closed subset of size $2^{L_\delta}$. This is possible because the product has a base of size at most $L_\delta$, hence at most $2^{L_\delta}$ closed subsets. Enumerate the pairs of a closed set of size $2^{L_\delta}$ and a colour, choosing fresh points by recursion. Transfer this colouring to $Z_\delta$ by the address map $x\mapsto(R_n(x))_{n<\omega}$, and colour the remaining points arbitrarily.

To verify density of each colour, take an open test $H\subseteq V$ and choose a root with closure inside $H$. At the root require $(2^\cc)^+$ children. At a node $s$ whose predecessor was split at level $\beta$, require $\nu_s=(2^{w_\beta})^+$ children. These cardinals are regular, greater than $\cc$, and less than $d$. By the unboundedness of widths meeting a node, we can choose a level $\beta_s<\sigma$ strictly above the preceding level at which the node meets at least $\nu_s$ cells. In the intersections with $\nu_s$ distinct cells choose children with closures inside the respective intersections.

Apply Lemma~\ref{prune} with labels $\beta_s\in\sigma$, since $\sigma^\omega=\cc<\cf\nu_s$. In the retained tree, write $\beta_n$ for the common splitting level at depth $n$ and $\nu_n$ for the number of children there (the latter is independent of the node by the choice rule, and pruning preserves it). Then
\[
\nu_n\le w_{\beta_n},\qquad \nu_{n+1}=(2^{w_{\beta_n}})^+.
\]
Let $\delta=\sup_n\beta_n$; this is less than $\sigma$ when $\sigma>\omega$ and equals $\omega$ otherwise. We have
\[
L=L_\delta=\sup_n w_{\beta_n}=\sup_n\nu_n,
\]
a strong limit greater than $\cc$ of countable cofinality. The number of branches is $2^L$, by
\[
2^L=\prod_{n<\omega}2^{w_{\beta_n}}\le\prod_{n<\omega}\nu_n\le L^\omega\le2^L.
\]
The corresponding words of cells form a closed subset of $\prod_n\R_{\beta_n}$: every permitted finite prefix determines a unique node, and membership is equivalent to compatibility of all finite prefixes. Passing to the prescribed ladder for $\delta$ preserves closedness. Indeed, the spaces of coherent cell sequences on either cofinal sequence are closed in their products (coherence is checked on pairs of coordinates), and are homeomorphic by reading the unique ancestor from a sufficiently late coordinate, with the inverse given by the same construction.

Every branch has a point in $H\cap Z_\delta$ realizing its address, by Lemma~\ref{branchpoint}. Thus the addresses realized in $H$ contain the closed subset of size $2^L$ just constructed. The chosen colouring takes every colour on $H$. This contradicts the choice of $U$.
\end{proof}

\begin{proof}[Proof of Theorem~\ref{mainfeeble}]
The assumption that $X$ is not $\cc$-resolvable led to the cardinal $d$ in \eqref{eq:d}. By Lemmas~\ref{regd} and~\ref{singd}, $d$ is a singular strong limit, contradicting Proposition~\ref{stronglimit}.
\end{proof}

\section{Sharpness of the continuum bound}\label{sec:sharp}

We construct the examples of Theorem~\ref{mainsharp} for all regular cardinals above the continuum in a single forcing extension. We use the singular cardinal hypothesis (SCH) above the first $\omega_1$-strongly compact cardinal, proved by Bagaria and Magidor~\cite{BagariaMagidor}.

\subsection{Forcing and a saturated ideal}

Work in a ground model $M$ with an $\omega_1$-strongly compact cardinal $\zeta$, so every $\zeta$-complete filter extends to a countably complete ultrafilter. Put $b=(2^{\aleph_0})^M$ and choose a regular $\eta>\max(\zeta,b^+)$. Starting with a cardinal $\rho_0>\eta$, let $\rho_{n+1}=2^{\rho_n}$ and $\rho=\sup_{n<\omega}\rho_n$. Then $\rho$ is a strong limit of countable cofinality. Coding a subset of $\rho$ by its restrictions to the $\rho_n$ gives $2^\rho=\rho^\omega$. Put $K=2^\rho$, which equals $\rho^+$ by SCH. Put $I=[0,1]$. Let $\PP=\Fn(K,I)$ be the forcing of at most countable partial functions from $K$ to $I$, ordered by reverse inclusion. Write $g=\bigcup G$ for the union of an $M$-generic filter $G$.

\begin{lemma}\label{forcing}
The forcing $\PP$ is countably closed and $b^+$-cc. It preserves all cardinals and cofinalities at least $(b^+)^M$. In $M[G]$ we have
\[
\cc=\aleph_1,\qquad \cc^+=(b^+)^M,\qquad
2^\lambda=K\quad(\cc\le\lambda<K).
\]
\end{lemma}
\begin{proof}
For any set $E$ in $M$, $\Fn(E,I)$ is $b^+$-cc. Indeed, given $b^+$ conditions, apply the generalized $\Delta$-system lemma for countable sets to their domains, using $b^\omega=b$ (see \cite{Jech}). Among the resulting $b^+$ conditions at most $b$ restrictions to the root are possible, so two conditions are compatible. Taking unions of descending sequences proves countable closure. Hence the forcing adds no new countable sequences of ground-model objects and preserves $\omega_1$. The chain condition preserves cardinals and cofinalities at least $b^+$. By density, $g$ is total and $g\restr\omega_1$ maps onto $I^M$, since any condition can be extended to take a prescribed value at an unused ordinal below $\omega_1$. Since no reals are added, $\cc=\aleph_1$ and $\cc^+=(b^+)^M$.

Partition $K$ into $K$ disjoint blocks of order type $\omega_1$. Two blocks yield different sequences of values of $g$, since one can always assign different values at corresponding unused positions. Hence $2^{\omega_1}\ge K$. For the reverse inequality, $|\PP|=K^\omega=K$ in $M$. For each infinite cardinal $\delta<K$ in $M$, a name for a subset of $\delta$ can be represented by a sequence of $\delta$ labelled antichains, each of size at most $b$, deciding membership. There are at most $K^{b\cdot\delta}=K$ such sequences, since $K=2^\rho$ and $\delta\le\rho$. Together with the lower bound at $\omega_1$, this yields the claimed values of $2^\lambda$.
\end{proof}

\begin{lemma}\label{sizelemma}
In $M$, if $\lambda\ge K$ and $\cf\lambda\ge\eta$, then $\lambda^{<\eta}=\lambda$.
\end{lemma}
\begin{proof}
Fix an infinite $a<\eta$. We prove by induction on cardinals $t\ge K$ that $t^a\le t^+$, with the sharper bound $t^a\le t$ if $\cf t>a$. The base case follows from $K=2^\rho$. When $\cf t>a$, all functions $a\to t$ have bounded range, and by induction the number of functions into each smaller initial segment is at most $t$. When $\nu=\cf t\le a$, $t$ is singular and $2^\nu<t$, so SCH gives $t^\nu\le t^+$. Cover $t$ by $\nu$ smaller initial segments and code a function by its partial restrictions to the inverse images of those segments. At each position at most $t$ choices are possible by induction and $2^a\le K$. Thus there are at most $t^+$ codes. Taking $t=\lambda$ establishes the lemma.
\end{proof}
Fix a regular $\lambda\ge K$ in $M$. By Lemma~\ref{sizelemma}, $\lambda^{<\eta}=\lambda$.

On $S=[\lambda]^{<\eta}=\{s\subseteq\lambda:|s|<\eta\}$ in $M$, the filter generated by the cones $\{s:a\subseteq s\}$ for $a\in[\lambda]^{<\eta}$ is $\eta$-complete. Extend it to a countably complete ultrafilter $\U$. It is fine, i.e. $\{s:\alpha\in s\}\in\U$ for every $\alpha<\lambda$. Also $|S|=\lambda$ and $\U$ is uniform: for any $A\in\U$, $\bigcup A=\lambda$ by fineness, so $|A|=\lambda$ since $\eta<\lambda$.

The ultrafilter is closed in $M$ under intersections of at most $b$ members. First, every function $S\to I$ is constant on a member of $\U$, by coding reals as binary sequences, choosing the large fibre of each bit and taking their countable intersection. If an intersection of at most $b$ members were not large, on its large complement choose an index of a missed member and code this index by a real. Constancy on a large set contradicts largeness of that member.

In the extension define the ideal
\[
\I=\{D\subseteq S:\exists N\in\mathcal N\ (D\subseteq N)\},
\qquad \mathcal N=(\Pp(S)\setminus\U)^M.
\]
Thus $\I$ consists of all subsets of old null sets, including new subsets.

\begin{lemma}\label{saturation}
In $M[G]$, $\I$ contains every subset of $S$ of size less than $\lambda$ and is $\cc^+$-saturated: any family of $\cc^+$ positive sets has two members with positive intersection.
\end{lemma}
\begin{proof}
By the $b^+$-cc, a new subset of size $\gamma<\lambda$ is covered by an old set of size less than $\lambda$: take a name for an enumeration of length $\gamma$ and, for each entry, collect the at most $b$ possible values from a maximal deciding antichain. Uniformity then gives the first assertion. Similarly, if $p\Vdash\dot D\in\I$, some single $N\in\mathcal N$ satisfies $p\Vdash\dot D\subseteq\check N$. Indeed, take a maximal antichain below $p$ choosing old null covers and use the closure of the old null ideal under at most $b$ unions.

Suppose $p$ forces that $(\dot D_\xi)_{\xi<b^+}$ consists of positive sets with pairwise null intersections. In $M$, for $\xi\ne\zeta$ choose $N_{\xi\zeta}\in\mathcal N$ with
\[
p\Vdash\dot D_\xi\cap\dot D_\zeta\subseteq\check N_{\xi\zeta}.
\]
Let $A_\xi=\{s\in S:\exists q\le p\ (q\Vdash\check s\in\dot D_\xi)\}$. Then $A_\xi\in\U$, since otherwise $p$ would force $\dot D_\xi$ to be null. For $s\in A_\xi$ choose a witnessing condition $p_{\xi,s}$ and put $p_{\xi,s}=p$ otherwise. On the large set $A_\xi\cap A_\zeta\setminus N_{\xi\zeta}$ the conditions $p_{\xi,s}$ and $p_{\zeta,s}$ are incompatible.

We derive an antichain of size $b^+$ in a partial-function forcing in $M$. Put $E=K^S/{=_{\U}}$, where equality modulo $\U$ means agreement on a member of $\U$. By countable completeness, for each $\xi$ the size of the domain of $p_{\xi,s}$ is a constant $m_\xi\in\omega\cup\{\omega\}$ on a large set. On that set list its graph as
\[
(u_{\xi,n}(s),v_{\xi,n}(s)),\qquad n<m_\xi,
\]
and complete these functions arbitrarily elsewhere. Each function $v_{\xi,n}:S\to I$ is constant modulo $\U$, with value $r_{\xi,n}$. Therefore
\[
q_\xi=\{([u_{\xi,n}]_{\U},r_{\xi,n}):n<m_\xi\}\in\Fn(E,I).
\]
It is a function because within each listed graph the arguments are distinct. For $\xi\ne\zeta$ incompatibility of the graphs holds on a large set. Since only countably many pairs of list positions can witness a conflict, countable completeness gives a fixed pair witnessing conflict on a large set. The corresponding entries of $q_\xi,q_\zeta$ have the same argument and different values. This contradicts the $b^+$-cc of $\Fn(E,I)$ proved in Lemma~\ref{forcing}. Since old $b^+$ is new $\cc^+$, saturation follows.
\end{proof}

\subsection{Embedding the ideal into a cube}

Work first in $M$. For each $s\in S$ choose an injection $e_s:\Pp(s)\to K$; this is possible because $|s|<\eta<\rho$. For $A\subseteq\lambda$, let $f_A(s)=e_s(A\cap s)$. Distinct subsets $A,B$ give distinct functions modulo $\U$: a point of their symmetric difference belongs to a large cone on which the functions differ. Discard the at most $K$ functions equivalent to constants. There remain $2^\lambda$ functions, pairwise inequivalent and not equivalent to constants.

Take a set $J$ of $(2^\lambda)^M$ coordinates and assign distinct remaining functions $f_j$ to them. At each coordinate $j$ allow an exceptional set $B_j\in\mathcal N$ on which values will be prescribed. Allocate disjoint sets of coordinates, each of size $(2^\lambda)^M$, to each of the following requirements in $M$:
\begin{itemize}
\item for a specified $N\in\mathcal N$, prescribe zero on $B_j=N$;
\item for a specified set $B_j\subseteq S$ of size at most two, prescribe given values in $\{0,1\}$ on its points.
\end{itemize}
There are at most $(2^\lambda)^M$ requirements, so this allocation is possible. The exceptional sets of size at most two are null by uniformity. Use the empty exception for any remaining coordinates.

In $M[G]$ define $x_s\in I^J$ for $s\in S$ by using the prescribed values on exceptions and setting $x_s(j)=g(f_j(s))$ when $s\notin B_j$. The requirements for pairs ensure that $s\mapsto x_s$ is one-to-one. Put $X=\{x_s:s\in S\}$.

\begin{lemma}\label{fullprojection}
For every at most countable $F\subseteq J$ and every $y\in I^F$, the set $\{s\in S:x_s\restr F=y\}$ is positive for $\I$, and hence has cardinality $\lambda$.
\end{lemma}
\begin{proof}
By countable closure $F,y$ belong to $M$. Given $p\in\PP$ and $N\in\mathcal N$, choose $s\in S\setminus N$ satisfying
\[
s\notin\bigcup_{j\in F}B_j,\qquad f_j(s)\notin\operatorname{dom}p\ (j\in F),\qquad f_j(s)\ne f_k(s)\ (j\ne k\text{ in }F).
\]
Each individual restriction holds on a large set: the exceptions are null, the functions are inequivalent to constants and pairwise inequivalent. Countable completeness permits their simultaneous satisfaction. Extend $p$ by assigning $g(f_j(s))=y(j)$ for all $j\in F$. Thus it is dense to find a realizing index outside any prescribed old null set. Genericity proves positivity, and Lemma~\ref{saturation} gives the cardinality.
\end{proof}

\begin{lemma}\label{nowheredense}
For each $D\in\I$, $\{x_s:s\in D\}$ is nowhere dense in $X$.
\end{lemma}
\begin{proof}
Take $N\in\mathcal N$ covering $D$. Given a nonempty basic open box, take a coordinate $j$ assigned to $N$ outside its finite support and add the requirement $x(j)>1/2$. By Lemma~\ref{fullprojection} the new box meets $X$, and it misses every point indexed by $D$ because their $j$th coordinates are zero.
\end{proof}

\begin{lemma}\label{cubetop}
If a subspace $Y$ of a cube $I^J$ projects onto $I^F$ for every at most countable $F\subseteq J$, then $Y$ is Tychonoff, pseudocompact, connected and locally connected.
\end{lemma}
\begin{proof}
Tychonoffness is inherited. Suppose a continuous real-valued function $u$ on $Y$ is unbounded. For each $n$ choose a basic open box $O_n$ meeting $Y$ on whose trace $|u|>n$, and a point $y_n\in O_n\cap Y$. Let $F$ be the countable union of the finite supports of the boxes. Compact metrizability of $I^F$ yields a subsequence $y_{n_k}\restr F$ converging to $z\in I^F$. Choose $y\in Y$ projecting to $z$. Every basic neighbourhood of $y$ in $Y$ meets $O_{n_k}\cap Y$ for all sufficiently large $k$: on its coordinates in $F$ use the values of $y_{n_k}$, and on its remaining coordinates use those of $y$, and apply surjectivity of the countable projection. This contradicts continuity of $u$ at $y$.

For connectedness, let $B$ be the cube itself or a nonempty basic open box with interval sides. Then $Y\cap B$ is dense in $B$ and realizes all countable coordinate assignments in $B$, by adjoining the finite support of $B$ to the prescribed coordinates. The product $B$ is connected and has the countable chain condition, the latter by the $\Delta$-system lemma for finite supports and countability of the bases of the factors. If $Y\cap B$ were separated into two nonempty clopen sets, write them as its traces on open sets $U_0,U_1$ in $B$. The $U_i$ are disjoint by density. Each $U_i$ has a countable disjoint family of basic boxes with union dense in $U_i$, obtained by maximality and the chain condition. Thus $\cl_B U_i$ is determined by countably many coordinates: the union of those boxes is a full inverse image under the projection onto their combined supports, and the same is true of its closure because the projection is open. The closures cover $B$ by density and intersect by connectedness of $B$. Their intersection is determined by countably many coordinates, so meets $Y\cap B$, contradicting the fact that the two traces are disjoint and closed in $Y\cap B$. Hence each such trace is connected; they form a base, proving both connectedness and local connectedness.
\end{proof}

\subsection{Completing the range of regular cardinalities}

\begin{lemma}\label{smallsharp}
If $\cc<\lambda$ and $2^\cc=2^\lambda$, there is a connected, locally connected Tychonoff pseudocompact space $X$ of size and dispersion character $\lambda$ in which every pairwise disjoint family of somewhere dense sets has size at most $\cc$.
\end{lemma}
\begin{proof}
Put $J=\Pp(\cc)$, so $|J|=2^\lambda$. First construct a set $C\subseteq I^J$ of size $\cc$ with all countable projections surjective. For every at most countable $a\subseteq\cc$ and every at most countable partial map $h:\Pp(a)\to I$, take the point having coordinate $h(A\cap a)$ at $A\in J$ whenever defined, and zero otherwise. There are at most $\cc^\omega=\cc$ such points. Given a countable family of distinct coordinates $A$, choose a countable $a$ separating their traces by taking one element of each pairwise symmetric difference. A suitable $h$ then realizes arbitrary prescribed values on these coordinates. This proves the claimed projection property (and a single coordinate gives the lower bound $|C|\ge\cc$).

By \cite[Theorem 3.3]{LipPseudo}, the cube $I^J$ has a dense submaximal subspace $E$ with $|E|=\Delta(E)=\lambda$. A space is submaximal if every dense subset is open. Put $X=C\cup E$. Then $|X|=\Delta(X)=\lambda$ and Lemma~\ref{cubetop} gives the required topological properties. A disjoint family of somewhere dense subsets of $X$ has at most $\cc$ members meeting $C$. Each remaining member $D$ is a subset of $E$ somewhere dense in $E$, because $E$ is dense in $X$. Choose a nonempty open set $O$ in $E$ in which $D\cap O$ is dense. The set $(D\cap O)\cup(E\setminus O)$ is dense in $E$ and hence open, so $D$ contains the nonempty open set $D\cap O$ of $E$. The dense subspace $E$ of the ccc cube is ccc. Thus there are at most countably many remaining members, as their nonempty open subsets are pairwise disjoint.
\end{proof}

\begin{proof}[Proof of Theorem~\ref{mainsharp}]
Work in the extension of Lemma~\ref{forcing}, where $\CH$ holds and $2^\cc=K$. Let $\lambda>\cc$ be regular. If $\lambda\ge K$, then $\lambda$ was regular in $M$, so the construction above applies. By Lemma~\ref{fullprojection}, every nonempty basic open set in $X$ has size $\lambda$. Lemma~\ref{cubetop} gives the required topological properties. By Lemmas~\ref{saturation} and~\ref{nowheredense}, every set of size less than $\lambda$ is nowhere dense and every somewhere dense set has a positive index set. Among $\cc^+$ such index sets, two have positive intersection, necessarily of size $\lambda$. In particular, a disjoint family of somewhere dense sets has size at most $\cc$.

If $\cc<\lambda<K$, then $2^\lambda=2^\cc$ by Lemma~\ref{forcing}, and Lemma~\ref{smallsharp} gives the example.

In both cases $X\subseteq I^J$ projects onto every countable subproduct. Choose distinct $j_n\in J$ for $n<\omega$. For each $r\in I$ put
\[
D_r=\{x\in X:x(j_n)=r\text{ for all sufficiently large }n\}.
\]
The sets $D_r$ are pairwise disjoint and dense in $X$. Indeed, a basic open box restricts only finitely many coordinates, so we can prescribe values in that box and the constant value $r$ on the remaining $j_n$. The projection property realizes these prescriptions. Restricting the $D_r$ to any nonempty open subspace gives $\cc$ disjoint dense subsets there. Each dense subset of such a subspace is somewhere dense in $X$, so the bound on disjoint families rules out $\cc^+$-resolvability. The forcing does not depend on $\lambda$, as required.
\end{proof}

\begin{corollary}\label{threshold}
If $\ZFC$ with an $\omega_1$-strongly compact cardinal is consistent, then $\ZFC$ does not prove the existence of a cardinal $\delta$ such that every Tychonoff pseudocompact space of dispersion character at least $\delta$ is $\cc^+$-resolvable.
\end{corollary}
\begin{proof}
In the model of Theorem~\ref{mainsharp}, for any cardinal $\delta$ take a regular $\lambda>\max(\cc,\delta)$. The corresponding space refutes the proposed bound.
\end{proof}

Corollary~\ref{threshold} requires examples only for unboundedly many regular cardinals. For this weaker conclusion one can avoid SCH. Keep $\zeta,\eta$ as above and put $K=2^\rho$ for any cardinal $\rho>\eta$. The countable closure and chain condition arguments of Lemma~\ref{forcing} still give $\cc=\aleph_1$ and $\cc^+=(b^+)^M$ in the extension. In $M$ take $\lambda=(2^\gamma)^+$ for arbitrarily large $\gamma\ge K$. For each infinite $a<\eta$, every map $a\to\lambda$ has bounded range and $(2^\gamma)^a=2^\gamma$, so $\lambda^{<\eta}=\lambda$. The ideal and cube constructions therefore apply to these $\lambda$ without any calculation of the powers below $K$.

\section{Countable compactness and the cofinality bound}\label{sec:countable}

Throughout Sections~\ref{sec:countable} and~\ref{sec:singular}, $X$ is $\pi$-regular and countably compact. In particular, every sequence $(x_n)_{n<\omega}$ has a cluster point in $X$, that is, a point of $\bigcap_{m<\omega}\cl_X\{x_n:n\ge m\}$.

\begin{lemma}[An elementary dispersion bound]\label{elementarydispersion}
If $V$ is a crowded nonempty open subspace of $X$, then $\Delta(V)\ge\cc$.
\end{lemma}
\begin{proof}
Fix a nonempty open $O\subseteq V$. Choose nonempty open sets $G_s$ for $s\in 2^{<\omega}$, with $\cl_XG_\varnothing\subseteq O$, so that the closures of $G_{s^\frown 0}$ and $G_{s^\frown 1}$ are disjoint and contained in $G_s$. To do so, first choose two distinct points in $G_s$, separate them by disjoint open subsets of $G_s$ using Hausdorffness, and apply $\pi$-regularity inside each. For every $z\in 2^\omega$, the nested nonempty closed sets $\cl_XG_{z\restr n}$ have nonempty intersection by countable compactness. Choose one point of the intersection. These points lie in $O$ and are distinct for distinct branches by disjointness of the closures at a split. Hence $|O|\ge\cc$.
\end{proof}

\begin{lemma}[Closure ranks]\label{closurerank}
Let $\kappa$ be an uncountable regular cardinal, $H\subseteq X$ nonempty and open, and $(A_\alpha)_{\alpha<\kappa}$ an increasing family of nowhere dense subsets of $H$ whose union is dense in $H$. Then $H$ is $\kappa$-resolvable.
\end{lemma}
\begin{proof}
For $\delta\le\kappa$ put $F_\delta=\cl_X\bigcup_{\alpha<\delta}A_\alpha$ and $r(x)=\min\{\delta\le\kappa:x\in F_\delta\}$ for $x\in H$. We show that for every nonempty open $O\subseteq H$, $r[O]$ contains $S^\kappa_\omega\cap C$ for some club $C\subseteq\kappa$.

For each finite strictly increasing sequence $s$ of ordinals below $\kappa$, choose a nonempty open set $G_s$, beginning with $\cl G_\varnothing\subseteq O$, and for $\alpha$ above all entries of $s$ choose
\[
\cl G_{s^\frown\langle\alpha\rangle}\subseteq G_s\setminus\cl A_\alpha.
\]
This is possible by $\pi$-regularity and nowhere density. Also choose $x_s\in G_s\cap A_{b(s)}$ for some $b(s)<\kappa$, using density. The limit ordinals $\delta<\kappa$ closed under $b$ (i.e. $b(s)<\delta$ whenever the entries of $s$ are below $\delta$) form a club by Lemma~\ref{historyclub} applied with a singleton parameter set and $b$ extended by zero to other sequences. For such $\delta$ of cofinality $\omega$, choose a strictly increasing sequence $\alpha_n\to\delta$ and put $s_n=\langle\alpha_0,\ldots,\alpha_n\rangle$. Let $x$ be a cluster point of $(x_{s_n})$. Then $x\in O\cap F_\delta$ and $x\in\cl G_{s_n}$ for every $n$. Thus $x\notin\cl A_{\alpha_n}$, and for each $\beta<\delta$, $F_\beta\subseteq\cl A_{\alpha_n}$ for sufficiently large $n$. Consequently $r(x)=\delta$. Apply Solovay's theorem \cite[Theorem 8.10]{Jech} to partition $S^\kappa_\omega$ into $\kappa$ stationary sets and take their inverse images under $r$.
\end{proof}

For $E\subseteq V$ we say that $f:E\to\kappa$ is unbounded on open sets in $V$ if $f[E\cap O]$ is unbounded in $\kappa$ for every nonempty open $O\subseteq V$. In particular, $E$ is dense in $V$. This is a colouring formulation of monotone $\kappa$-resolvability (cf.~\cite{SoukupStanley}).

\begin{proposition}\label{monotone}
Let $V$ be a nonempty open subset of $X$ and $\kappa$ an uncountable regular cardinal. If some $f:E\to\kappa$, $E\subseteq V$, is unbounded on open sets in $V$, then $V$ is $\kappa$-resolvable.
\end{proposition}
\begin{proof}
Suppose otherwise. By Lemma~\ref{glue} there is a nonempty open $W\subseteq V$ containing no nonempty $\kappa$-resolvable subspace. Restrict $E$ and $f$ to $W$. Two consequences of Lemma~\ref{closurerank} are useful.

First, for every nonempty open $O\subseteq W$ and $\gamma<\kappa$, there are $\beta<\kappa$ and a nonempty open $U\subseteq O$ in which $\{x\in E:\gamma\le f(x)<\beta\}$ is dense. Otherwise the intersections with $O$ of these sets for $\beta<\kappa$ would form an increasing family of nowhere dense sets with dense union, by unboundedness of $f$. Second, if $h:W\to\kappa$ has closed sublevel sets $\{h\le\alpha\}$, then each nonempty open $O\subseteq W$ contains a nonempty open set on which $h$ is bounded. Otherwise the sublevel sets would all be nowhere dense in $O$ and Lemma~\ref{closurerank} would apply.

Recursively for $\eta<\kappa$ construct disjoint dense subsets $D_\eta\subseteq E$ of $W$, together with maps $b_\eta:W\to\kappa$ with closed sublevel sets and $f(x)<b_\eta(x)$ for $x\in D_\eta$. At stage $\eta$, set $h(x)=\sup_{\zeta<\eta}b_\zeta(x)$, with empty supremum zero. Regularity of $\kappa$ gives $h(x)<\kappa$ and its sublevel sets are closed by intersection. Inside any nonempty open subset of $W$, the second observation gives a nonempty open set on which $h\le\alpha$ for some $\alpha<\kappa$. Apply the first consequence with $\gamma=\alpha+1$ to find a nonempty open $U$ therein and $\beta_U<\kappa$ such that
\[
D(U)=\{x\in U\cap E:h(x)<f(x)<\beta_U\}
\]
is dense in $U$. Take a maximal disjoint family of such open sets; their union is dense in $W$. Define $D_\eta=\bigcup_U D(U)$ and $b_\eta=\beta_U$ on each $U$, zero elsewhere. The strict superlevel sets of $b_\eta$ are open, so the sublevel sets are closed. On $D_\eta$ we have $f>h$, while on each earlier $D_\zeta$ we have $f<b_\zeta\le h$. This proves disjointness. The recursion gives $\kappa$ disjoint dense sets in $W$, a contradiction.
\end{proof}

\begin{corollary}\label{localcf}
Let $V$ be nonempty and open in $X$, with $|V|=\Delta(V)=\lambda$ and $\cf\lambda>\omega$. Then $V$ is $\cf\lambda$-resolvable.
\end{corollary}
\begin{proof}
Put $\theta=\cf\lambda$ and write $V=\bigcup_{i<\theta}V_i$ as an increasing union of sets of size less than $\lambda$. Define $f(x)=\min\{i:x\in V_i\}$. If $f$ were bounded by $i$ on a nonempty open set, that set would lie in $V_i$, contrary to $\Delta(V)=\lambda$. Apply Proposition~\ref{monotone}.
\end{proof}

\section{Maximal resolvability at singular cardinals}\label{sec:singular}

For $Y\subseteq X$, write $[Y]^\omega$ for the family of countably infinite subsets of $Y$. For $B\in[X]^\omega$, let $B'$ denote its set of accumulation points in $X$. Since $X$ is countably compact and $T_1$, $B'$ is nonempty and every neighbourhood of a point of $B'$ meets $B$ in infinitely many points.

\begin{lemma}[Ordering requirements]\label{order}
Let $(\mathcal R_i)_{i\in I}$ be a family of sets and let $\tau_i$ be infinite cardinals with $|I|,|\mathcal R_i|\le\tau_i$ for each $i\in I$. The pairs $(i,r)$ with $r\in\mathcal R_i$ can be well-ordered so that each pair with index $i$ has fewer than $\tau_i$ predecessors.
\end{lemma}
\begin{proof}
Identify $I$ with $|I|$ and inject $\mathcal R_i$ into $\tau_i$. Order the pairs of ordinals $(i,\xi)$ by increasing $\max(i,\xi)$ and lexicographically within each level. Predecessors of a pair of maximum $\gamma<\tau_i$ lie in $(\gamma+1)^2$, of cardinality less than $\tau_i$.
\end{proof}

\begin{lemma}[{Accumulation witnesses, cf. the proof of \cite[4.1]{LipCAP}}]\label{witness}
Let $\mu>\omega$ have countable cofinality and let $Y,T\subseteq X$ with $|T|\le\mu$. Suppose $B'\cap T\ne\varnothing$ for all $B\in[Y]^\omega$. Call $p\in T$ good for $Y$ if for each $R\subseteq Y$ of size less than $\mu$ there is a $B\in[Y\setminus R]^\omega$ with $p\in B'$. Then the closure of every $A\subseteq Y$ of size $\mu$ contains a good point.
\end{lemma}
\begin{proof}
For each non-good $p\in T$ choose $R_p\subseteq Y$ of size less than $\mu$ such that $p\notin B'$ for every $B\in[Y\setminus R_p]^\omega$. Fix an injection $e:T\to\mu$ and an increasing sequence of infinite cardinals $\nu_n<\mu$ cofinal in $\mu$. Let $M_n$ consist of non-good $p$ with $e(p)<\nu_n$ and $|R_p|\le\nu_n$. Choose distinct $a_n\in A\setminus\bigcup_{p\in M_n}R_p$, possible since this union has size at most $\nu_n$. By hypothesis some $p\in T$ accumulates the set of all $a_n$. If it is non-good, then $p\in M_n$ for some $n$, and the tail from $n$ onwards avoids $R_p$, a contradiction. Thus $p$ is good and belongs to $\cl A$.
\end{proof}

\begin{corollary}\label{sync}
For each $i\in I$, suppose $Y_i,T_i,\mu_i$ satisfy the hypotheses of Lemma~\ref{witness}, and $|I|\le\mu_i$. There is one colouring of $\bigcup_iY_i$ into $\sup_i\mu_i$ such that whenever $A\subseteq Y_i$ has size $\mu_i$ and $\cl A\subseteq H$ for an open $H\subseteq X$, every colour below $\mu_i$ occurs on $H\cap\bigcup_iY_i$.
\end{corollary}
\begin{proof}
For each $i$ take as requirements the pairs $(p,\xi)$ with $p$ good for $Y_i$ and $\xi<\mu_i$. There are at most $\mu_i$ requirements. Use Lemma~\ref{order} with $\tau_i=\mu_i$. At each step fewer than $\mu_i$ points have been used, as each preceding requirement used only countably many and $\mu_i>\omega$. Choose a fresh countably infinite witness for the good point $p$ and assign colour $\xi$ to all its members. Complete the colouring arbitrarily. By Lemma~\ref{witness}, some good point lies in $\cl A\subseteq H$, and every witness for it meets $H$. The conclusion follows.
\end{proof}

\begin{proposition}\label{cfomega}
Let $V$ be nonempty and open in $X$, with $|V|=\Delta(V)=\lambda$ and $\cf\lambda=\omega$. Then $V$ is maximally resolvable.
\end{proposition}
\begin{proof}
Since $\Delta(V)=\lambda$ is infinite, $V$ is crowded and Lemma~\ref{elementarydispersion} gives $\lambda\ge\cc>\omega$. We show that the points of $V$ good for $V$ are dense in $V$. Given a nonempty open $O\subseteq V$, choose a nonempty open $G$ with $\cl_X G\subseteq O$. Every $B\in[G]^\omega$ has an accumulation point in $\cl_X G\subseteq V$. Since $|G|=\lambda$, Lemma~\ref{witness} with $A=Y=G$, $T=V$ and $\mu=\lambda$ gives a point $p\in\cl_X G$ good for $G$. It is good for $V$ as well, since for each $R\subseteq V$ of size less than $\lambda$ we can apply goodness in $G$ to $R\cap G$.

Enumerate the pairs $(p,\xi)$ with $p\in V$ good for $V$ and $\xi<\lambda$ in order type at most $\lambda$. For each pair choose a countably infinite set of previously unused points of $V$ accumulating at $p$. This is possible by goodness, since fewer than $\lambda$ points have been used at each stage. For each $\xi$ the union of the sets chosen for $\xi$ is dense in $V$, as its closure contains every good point. These unions are pairwise disjoint.
\end{proof}

\begin{corollary}[Maximal resolvability in ZFC]\label{zfccases}
Let $V$ be nonempty and open in $X$ with $|V|=\Delta(V)=\lambda$. If $\lambda$ is regular or has countable cofinality, then $V$ is maximally resolvable.
\end{corollary}
\begin{proof}
If $\lambda$ is uncountable and regular, Corollary~\ref{localcf} gives $\cf\lambda=\lambda$ disjoint dense sets. If $\cf\lambda=\omega$, apply Proposition~\ref{cfomega}.
\end{proof}

\begin{proof}[Proof of Theorem~\ref{maincf}]
Apply Corollary~\ref{localcf} to $V=X$ when $\cf\lambda>\omega$. When $\cf\lambda=\omega$, Proposition~\ref{cfomega} gives the stronger conclusion of maximal resolvability.
\end{proof}

\subsection{Singular cardinals of uncountable cofinality}

Let $\lambda$ be singular with $\theta=\cf\lambda>\omega$. Fix a continuous strictly increasing sequence of infinite cardinals $(\mu_i)_{i<\theta}$ cofinal in $\lambda$ with $\mu_0>\theta$. Consider the local hypothesis
\begin{equation}\label{stationaryhyp}
S=\{i<\theta:\cf i=\omega,\ 2^{\mu_i}=\mu_i^+\}\text{ is stationary in }\theta.
\end{equation}

\begin{theorem}\label{localsingular}
If \eqref{stationaryhyp} holds and $V$ is nonempty open in $X$ with $|V|=\Delta(V)=\lambda$, then $V$ is $\lambda$-resolvable.
\end{theorem}
\begin{proof}
Enumerate $V$ without repetition as $(v_\alpha)_{\alpha<\lambda}$ and put $V_i=\{v_\alpha:\alpha<\mu_i\}$. For every $A\subseteq V$ of size $\lambda$, the equality $|A\cap V_i|=\mu_i$ holds on a club in $\theta$. Indeed, for each $j<\theta$ choose $k(j)<\theta$ with $|A\cap V_{k(j)}|\ge\mu_j$ (otherwise $|A|\le\theta\cdot\mu_j<\lambda$). For limit $i$ closed under $k$, continuity of $(\mu_i)$ gives the equality. Also $\cf\mu_i=\omega$ for $i\in S$.

We first establish the following criterion: if $S_0\subseteq S$ is stationary, $H\subseteq V$ is nonempty open, and for every $i\in S_0$ there is $T_i\subseteq X$ of size at most $\mu_i$ meeting $B'$ for every $B\in[H\cap V_i]^\omega$, then $H$ is $\lambda$-resolvable. Apply Corollary~\ref{sync} to $Y_i=H\cap V_i$ for $i\in S_0$. Given a nonempty open $O\subseteq H$ and a colour $\xi<\lambda$, take nonempty open $G$ with $\cl G\subseteq O$. Since $|G|=\lambda$, choose $i\in S_0$ in the club of indices with $|G\cap V_i|=\mu_i$, large enough that $\xi<\mu_i$. Then $A=G\cap V_i$ satisfies $\cl A\subseteq O$, so the common colouring realizes $\xi$ in $O$. Extend it arbitrarily to the rest of $H$.

Now start with an arbitrary nonempty open $W\subseteq V$. For each $i\in S$ consider all requirements
\[
(A,\xi),\qquad A\subseteq W\cap V_i,\quad \cl A\subseteq W,
\quad |\cl A|>\mu_i,\quad \xi<\mu_i.
\]
There are at most $2^{\mu_i}=\mu_i^+$ requirements with index $i$. Use Lemma~\ref{order} with $\tau_i=\mu_i^+$ to choose, for every requirement, a fresh point in $\cl A$ and assign it colour $\xi$. This is possible since at most $\mu_i$ points were used before the step. Complete this first colouring arbitrarily on $W$.

If all colour classes are dense in $W$, it is $\lambda$-resolvable. Otherwise choose a colour $\xi<\lambda$ and a nonempty open set $H$ whose closure lies inside an open subset of $W$ omitting $\xi$. For each $i\in S$ with $\mu_i>\xi$ we have $|\cl(H\cap V_i)|\le\mu_i$, since otherwise the requirement for $A=H\cap V_i$ and $\xi$ would have assigned that colour in $\cl H$. The set $S_0=\{i\in S:\mu_i>\xi\}$ is stationary, since it contains a tail of $S$. For $i\in S_0$ put $T_i=\cl_X(H\cap V_i)$. By countable compactness, $T_i$ meets $B'$ for every $B\in[H\cap V_i]^\omega$. The criterion just proved yields a new colouring resolving $H$ into $\lambda$ dense sets. Thus every nonempty open $W\subseteq V$ contains a nonempty open $\lambda$-resolvable subspace. Lemma~\ref{glue} finishes the proof.
\end{proof}

\begin{proof}[Proof of Theorem~\ref{maingch}]
The assertion is immediate if $X$ has an isolated point, since then $\Delta(X)=1$. Suppose $X$ is crowded. Given a nonempty open $H\subseteq X$, choose a nonempty open $V\subseteq H$ of least possible cardinality, say $\lambda$. By minimality, every nonempty open subset of $V$ has size $\lambda$. Thus
\[
|V|=\Delta(V)=\lambda\ge\Delta(X)\ge\cc,
\]
where the last inequality follows from Lemma~\ref{elementarydispersion}.

By Corollary~\ref{zfccases}, $V$ is maximally resolvable if $\lambda$ is regular or has countable cofinality. If $\lambda$ is singular of uncountable cofinality $\theta$, the set in \eqref{stationaryhyp} is stationary because under $\GCH$ it equals $S^\theta_\omega$. Thus Theorem~\ref{localsingular} gives the same conclusion. In either case $V$ is $\Delta(X)$-resolvable. Since $H$ was arbitrary, Lemma~\ref{glue} completes the proof.
\end{proof}

\section{Concluding remarks and an open problem}

Theorem~\ref{mainfeeble} gives a continuum bound in $\ZFC$ for crowded $\pi$-regular feebly compact spaces. Theorem~\ref{mainsharp} shows, relative to the stated large-cardinal hypothesis, that even arbitrarily large dispersion character need not yield a larger bound for connected, locally connected Tychonoff pseudocompact spaces.

For $\pi$-regular countably compact spaces, the two cases covered by Corollary~\ref{zfccases} leave the following question.

\begin{problem}\label{openproblem}
Let $\lambda$ be a singular cardinal of uncountable cofinality. Must every $\pi$-regular countably compact space $X$ with $|X|=\Delta(X)=\lambda$ be maximally resolvable in $\ZFC$?
\end{problem}

For such an $X$, Corollary~\ref{pseudocor} and Theorem~\ref{maincf} give at least $\max(\cc,\cf\lambda)$ pairwise disjoint dense subsets. Thus any counterexample has $\lambda>\cc$. By Theorem~\ref{localsingular}, it must also fail \eqref{stationaryhyp} for every continuous strictly increasing sequence as in Section~\ref{sec:singular}.

For the general problem it suffices to settle the local version of Problem~\ref{openproblem}, where $X$ is replaced by a nonempty open subspace $V$ of a $\pi$-regular countably compact space. Indeed, if maximal resolvability fails in the ambient space, the minimum-cardinality argument in the proof of Theorem~\ref{maingch} yields such a $V$ with $|V|=\Delta(V)$ that is not maximally resolvable. By Corollary~\ref{zfccases} and Theorem~\ref{localsingular}, $|V|$ is singular of uncountable cofinality and no sequence at $|V|$ satisfies \eqref{stationaryhyp}. The distinction matters because $V$ need not itself be countably compact.

\section*{Acknowledgements}
The author used ChatGPT (OpenAI) to develop the arguments, organize the proofs, prepare the manuscript and formalize the results in Lean.

\end{document}